\documentclass[oneside,open=any, abstract=on, paper=a4, fontsize=11pt]{scrartcl}
\pdfoutput=1

\usepackage[a4paper,top=35mm,bottom=30mm,left=25mm,right=25mm]{geometry}
\usepackage[english]{babel}
\usepackage[utf8]{inputenc}
\usepackage{xargs} 
\usepackage{graphicx} 
\usepackage{amssymb}
\usepackage{amsmath}
\usepackage{amsthm} 
\usepackage{mathtools} 
\usepackage{bm} 
\usepackage[numbers, square]{natbib} 
\usepackage{physics} 
\usepackage{enumitem} 
\usepackage{tabularx} 
\usepackage{caption} 
\usepackage{booktabs}
\usepackage{csquotes} 
\usepackage[]{placeins}
\usepackage[activate=true,final,tracking=true,kerning=true,factor=1100,stretch=10,shrink=10]{microtype} 
\usepackage[pdfauthor={}]{hyperref}
\usepackage[ruled,vlined]{algorithm2e}
\usepackage[capitalize,noabbrev]{cleveref} 
\usepackage{autonum} 
\usepackage{xspace}

\makeatletter
\DeclareRobustCommand\onedot{\futurelet\@let@token\@onedot}
\def\@onedot{\ifx\@let@token.\else.\null\fi\xspace}

\MakeOuterQuote{"}

\addto\extrasenglish{

}

\newcolumntype{Y}{>{\centering\arraybackslash}X} 

\setenumerate{label=(\arabic*),itemsep=0mm} 

\renewcommand{\epsilon}{\varepsilon}
\renewcommand{\phi}{\varphi}
\renewcommand{\grad}{\nabla}
\renewcommand{\Im}{\operatorname{Im}}

\newcommand{\R}{\mathbb{R}}
\newcommand{\N}{\mathbb{N}}

\newcommand{\cH}{\mathcal{H}}

\newcommand{\cM}{\mathcal{M}}

\newcommand{\T}{\mathrm{T}}
\newcommand{\rR}{\mathrm{R}}
\newcommand{\F}{\mathrm{F}}
\newcommand{\rN}{\mathrm{N}}
\newcommand{\id}{\mathrm{id}}
\newcommand{\Proj}{\mathrm{P}}
\newcommand{\inner}[2]{\left( #1,\, #2 \right)}
\newcommand{\innerA}[2]{\left( #1,\, #2 \right)}
\DeclareMathOperator*{\rgrad}{grad}

\DeclareMathOperator*{\ngrad}{ngrad}

\DeclareMathOperator*{\argmin}{arg\,min}
\DeclareMathOperator*{\cond}{cond}
\DeclareMathOperator{\diag}{diag}
\DeclareMathOperator{\dist}{dist}

\def\wrt{w.r.t\onedot}
\def\eg{e.g\onedot}
\def\ie{i.e\onedot}

\theoremstyle{definition}
\newtheorem{definition}{Definition}[section]
\newtheorem{example}[definition]{Example}
\newtheorem*{example*}{Example}
\newtheorem{remark*}{Remark}
\newtheorem{remark}[definition]{Remark}
\theoremstyle{plain}
\newtheorem{lemma}[definition]{Lemma}
\newtheorem*{lemma*}{Lemma}
\newtheorem{proposition}[definition]{Proposition}
\newtheorem{theorem}[definition]{Theorem}

\numberwithin{equation}{section}

\title{Natural Riemannian Non-Linear \\ Conjugate Gradient Method}
\author{
    Nikolas Klug\thanks{Institute of Mathematics, University of Augsburg, 86159 Augsburg, Germany. n.klug@uni-a.de}  
    \and Hiroyuki Sato\thanks{Department of Mathematical Sciences, Ritsumeikan University, Kusatsu, Shiga 525-8577, Japan} 
    \and André Uschmajew\thanks{Institute of Mathematics \& Centre for Advanced Analytics and Predictive Sciences, University of Augsburg, 86159 Augsburg, Germany}  
}
\date{}

\begin{document}
	\maketitle

\medskip
    
    \begin{abstract}
        We propose a natural Riemannian non-linear conjugate gradient (naCG) method which combines the ideas of Amari's natural gradient and the non-linear conjugate gradient (CG) method in a Riemannian optimization setting.
        Interpreting naCG as a momentum method, this complements recent approaches for accelerating natural gradient descent with momentum.
        Under standard assumptions on the target function, the retraction and the transport map, we show that the naCG method has a global convergence property.
        For practical computation, we adapt the projection transport map and several widely used CG coefficients to naCG and provide explicit formulas.
        Numerical experiments confirm our theoretical findings for tensor completion and physics-informed learning.
    \end{abstract}

    \smallskip
    
    \section{Introduction}
    Let $\cM$ be a finite-dimensional Riemannian manifold.
    For a continuously differentiable function $f: \cM \to \R$, we consider the minimization problem
    \begin{equation}
        \min_{x \in \cM} f(x) \, . \label{eq:optimization-problem}
    \end{equation}
    In many practical applications the elements of $\cM$ can only be stored and accessed through a differentiable parametrization map $\tau: \Theta \to \cM$, where $\Theta$ is another, usually more tractable, finite-dimensional Riemannian manifold, possibly a linear space.
    For example, $\cM$ might be a manifold of functions or a manifold of low-rank matrices or tensors.
    In such settings it is often not possible or practical to directly store elements $x \in \cM$.
    Instead, one stores parameters $\theta \in \Theta$ such that $\tau(\theta) = x$ and instead of solving~\eqref{eq:optimization-problem} directly, one solves the problem
    \begin{equation}
         \min_{\theta \in \Theta} g(\theta) \coloneqq (f \circ \tau)(\theta) \, .
    \end{equation}
    
    There are usually many possible parametrizations $\tau$.
    In first-order methods, especially those based on gradient descent, an unsuitable parametrization can impact convergence in a negative way.
    Of course, there can also be instances where the parametrization $\tau$ has a positive effect, for example when $\tau$ acts as a preconditioner.
    In many applications, however, especially when the parametrization $\tau$ is not carefully crafted, this is not the case. 
    In this work we therefore work under the assumption that the geometry of $\cM$ is better suited for the optimization problem~\eqref{eq:optimization-problem} than that of $\Theta$.
    
    In principle, the well developed theory of Riemannian optimization provides the tools for designing first- and second-order optimization methods based on the geometry of $\cM$ directly, see \eg~\cite{absil2008,boumal2023}. 
    This requires, however, a rather explicit description of tangent vectors, tangent space projections and retractions. 
    Two common scenarios where this is possible are submersed manifolds $\cM$ embedded in not too high-dimensional space (such as Stiefel manifolds), where the elements of the manifold can still be represented explicitly, and low-dimensional manifolds in high-dimensional space, such as manifolds of fixed-rank matrices and tensors, where the required operations can still be realized through efficient operations on parameters. 
    However, in more complicated scenarios of parametrized models, such as statistical models or neural networks, the required tools for Riemannian optimization on $\cM$ are not so easily available, as the geometry of $\cM$ is not known or too cumbersome.
        
    When using first-order methods, a popular way to address the negative effects of the parametrization $\tau$ is using the so-called natural gradient, a term coined by Amari~\cite{amari98}, as a descent direction instead of the standard gradient. 
    The natural gradient provides a representation of the Riemannian gradient on $\cM$ in the parameter space, and hence using it in descent methods on the parameter space $\Theta$ effectively emulates the Riemannian gradient descent method on $\cM$ in parameter space. 
    Similar to Gauss--Newton-type methods, it comes at the computational cost of solving a linear system in each step, but in turn can provide significant benefits.

    The Riemannian non-linear conjugate gradient (RCG) method is a powerful extension of Riemannian gradient descent based on acceleration via momentum~\cite{absil2008,sato21}.
    In this method, the search direction is determined as a linear combination of the current steepest-descent direction and the transported previous search direction.
    The goal of this work is to extend the idea of emulating Riemannian gradient descent on $\cM$ in parameter space through the natural gradient to the RCG method. 
    Besides using the natural Riemannian gradient instead of the standard Riemannian gradient, the key step for this is to determine a suitable ``natural'' version of the momentum transport in parameter space, as well as a corresponding ``natural'' RCG coefficient. 
    Since momentum transport on manifolds requires the concept of vector transport between tangent spaces, its realization in parameter space is not trivial. 
    We will identify one scenario, the so-called projection transport, where it turns out that it can be efficiently emulated through the parameters, leading to an entirely natural formulation of RCG which can be applied in practice.
    
    \paragraph*{Contributions and Outline.}
    
    In this work, we consider the natural gradient from a Riemannian perspective as a representative of the steepest-descent direction of the model manifold $\cM$ in the parameter space $\Theta$.
    We explicitly allow $\Theta$ to be a (finite-dimensional) manifold as well.
    In \cref{sec:natural-momentum} we briefly revisit the relevant aspects of the natural Riemannian gradient but refer to \cite{klug26} for a full derivation from a Riemannian perspective.
    We then formulate the general Riemannian momentum method, and derive the proposed natural Riemannian non-linear conjugate gradient (naCG) method (Algorithm~\ref{algo:rncg-ideal}) as a special case.
    In \cref{sec:projection-transport} we derive formulas to compute the update direction in practice for the special case where the transport map on the model manifold is the projection transport.
    
    There are different versions of the RCG method which differ primarily in the choice of the real-valued ``conjugacy'' coefficient.
    In a similar manner, different versions of our naCG method can be formulated.
    In \cref{sec:coefficients} we derive formulas for the ``natural'' adaptation of some of the most popular coefficients.
    In addition, in \cref{sec:restart} we briefly discuss restart strategies and how they can be applied to the proposed naCG method.

    Proving global convergence of the RCG method is known to be a difficult task and requires several technicalities.
    Several available results focus on the subsequential convergence of the Riemannian gradient to zero~\cite{sato22}.
    In \cref{sec:convergence} we show how the proposed naCG method can be interpreted as a classical RCG method \wrt a different, parametrization induced (semi-)metric.
    This allows us to obtain a global convergence proof along similar lines by adapting an existing result for the Fletcher--Reeves coefficient, see Theorem~\ref{thm:fr-global-convergence naCG}.
    
    In order to investigate the proposed naCG method and compare it to related methods in practice, we conduct numerical experiments for three applications in \cref{sec:experiments}.
    In particular, we compare it to a previously proposed ``natural conjugate gradient'' method~\cite{gonzalez06,honkela08,halla25}, which turns out to be merely an approximation of our proposed method.
    
    Let us note that most of the practical techniques presented in this paper do not rigorously require that $\cM$ is a smooth manifold, but rather that its parametrization is sufficiently smooth. 
    Since the proposed naCG method (\cref{algo:rncg-ideal}) operates entirely in the parameter space, its practical applicability hence goes beyond the idealized manifold setting.
    This is important for several potential applications, such as neural networks, which have been one of the model applications for Amari's original natural gradient method~\cite{amari98}. 
    A numerical experiment of this kind is included in \cref{sec:experiment-pinn}.
    
	\paragraph*{Related Work.}

    There has been recent interest in the acceleration of natural gradient descent using momentum.
    For linear parameter spaces $\Theta$, there are several publications mentioning a ``natural conjugate gradient'' method \cite{gonzalez06,honkela08,halla25}, which is obtained by taking the standard non-linear CG update rule and replacing the classical gradient with the natural gradient.
    That is, the search direction $\zeta_t$ is determined as 
    \begin{equation}
        \zeta_t = -\ngrad g(\theta_t) + \beta_{t} \zeta_{t-1} \, , \label{eq:qnacg-search-direction-linear-space}
    \end{equation}
    where $\ngrad g(\theta_t)$ denotes the natural gradient, $\zeta_{t-1}$ is the previous search direction and $\beta_t \in \R$.
    Importantly, the momentum term is left unchanged compared to the classical non-linear CG method.
    For $\beta_t$, \citet{gonzalez06} use the Fletcher--Reeves coefficient and  \citet{honkela08} use the Polak--Ribière--Polyak coefficient.
    In \cite{halla25}, $\beta_t$ is determined by jointly optimizing over step size and coefficient.
    We argue that for a true ``natural'' version of (Riemannian) non-linear CG, additional treatment of both the momentum vector and the CG coefficient is necessary.
    In particular, the momentum vector should be transported to the current parameter iterate in a suitable way in order to truly mimic the RCG method on $\cM$.
    The resulting formula is given in~\eqref{eq:natural-momentum} further below.
    The Riemannian adaptation of the search direction~\eqref{eq:qnacg-search-direction-linear-space}, where $\zeta_{t-1}$ is simply transported on $\Theta$ without taking $\tau$ into account, can be interpreted as an approximation to our proposed naCG method, for which we generally expect slower convergence.
    This is confirmed by numerical experiments, where we observe that the method~\eqref{eq:qnacg-search-direction-linear-space} is never better and sometimes worse than naCG.
    
    Let us also mention the early work~\cite{nishimori08} that proposed a ``natural conjugate gradient'' method on flag manifolds, which, however, by our terminology is in fact the RCG method and does not consider the influence of parametrizations.

    \citet{nouy26} recently proposed methods to accelerate natural gradient descent with momentum in linear spaces.
    Concretely, they adapt Heavy-Ball and Nesterov momentum to obtain corresponding ``natural'' methods.
    The Heavy-Ball momentum method is related to the RCG method in the sense that it is obtained by taking a linear combination of the current steepest-descent direction and the previous search direction, however, using different coefficients.
    One drawback of this method is that these coefficients, which are usually constant, have to be chosen manually as hyperparameters.
    Finding a theory-based choice for the coefficients was mentioned as an open question in~\cite{nouy26}.
    We argue that our naCG method can offer such a choice by automatically computing the RCG coefficient with one of the available formulas.
    We also note that \citet{nouy26} implicitly use the projection transport map in their work, which also appears as a practically useful special case of our framework.

	  \section{The Natural Riemannian Conjugate Gradient Method}
    \label{sec:nRCG}

    The setup of our work is optimization on a smooth finite-dimensional manifold $\cM$, which is parametrized by another smooth finite-dimensional manifold $\Theta$, or possibly even a linear space.
    By a parametrization, we mean a \emph{surjective} continuously differentiable map $\tau: \Theta \to \cM$ which is also a submersion. 
    We do not require $\tau$ to be injective.
    We refer to $\cM$ as the \emph{model manifold} and to $\Theta$ as the \emph{parameter manifold}.
    
    For $x \in \cM$ we write $T_x \cM$ for the tangent space of $\cM$ at $x$.
    We denote the derivative of $\tau$ at $\theta$ in the direction $\zeta \in T_\theta \Theta$ by $D\tau(\theta)[\zeta]$.
    The square brackets are occasionally omitted.
    The Riemannian metric on $T_x \cM$ is denoted by $\inner{p}{q}_x$ for $p, q \in \T_x \cM$.
    For a differentiable function $f: \cM \to \R$, the Riemannian gradient, that is, the unique tangent vector $g \in \T_x \cM$ satisfying $Df(x)[p] = \inner{g}{p}_x$, is denoted by $g = \rgrad f(x)$. 
    We refer to the monographs~\cite{absil2008} and~\cite{boumal2023} for the basics on Riemannian optimization methods.
    
	\subsection{Natural Riemannian Gradient and Momentum}
    \label{sec:natural-momentum}

	Consider the minimization of a real-valued, sufficiently smooth function $f: \cM \to \R$ on the model manifold $\cM$.
    Momentum-based acceleration of first-order optimization methods in Euclidean spaces relies on the idea of updating descent directions as linear combinations of the current negative gradient and the previous descent direction.
    In principle, this idea can be naturally generalized to the Riemannian setting, where the Euclidean gradient at $x_t$ is replaced with the Riemannian gradient $\rgrad f(x_t)$, and a retraction operator ${\rR_{x_t}: T_{x_t} \cM \to \cM}$ is used to map vectors (descent directions) from the tangent space $T_{x_t} \cM$ back to points on the manifold $\cM$.
    Assume that $p_{t-1} \in T_{x_{t-1}} \cM$ is the descent direction from iteration $t-1$.
    In order to form a linear combination with $\rgrad f(x_t)$, the tangent vector $p_{t-1}$ first needs to be mapped to the tangent space $T_{x_t} \cM$ at $x_t$.
    For that one uses a transport map $\T_{x_{t-1} \to x_t}: T_{x_{t-1}} \cM \to T_{x_t} \cM$.
    With this, a \emph{Riemannian momentum method} could be formulated in a very general form as an update rule
	\begin{equation}
		\begin{split}
			x_{t+1} 
			&= \rR_{x_t}(\gamma_t p_t)\, ,\\
			p_t 
			&= -\rgrad f(x_t) + \beta_t \T_{x_{t-1} \to x_t} (p_{t-1})\, .		 \label{eq:momentum-on-manifold}
		\end{split}
	\end{equation}
    Here, $\gamma_t > 0$ is a step size and one uses $p_0 = -\rgrad f(x_0)$.
	The coefficient $\beta_t \in \R$ is a parameter that depends on the specific method.
    For example, choosing $\beta_t = 0$ for all $t$ results in standard Riemannian gradient descent.
    When $\beta_t$ is a Riemannian version of one of the non-linear conjugate gradient coefficients, such as the Fletcher--Reeves coefficient~\cite{fletcher64} or the Polak--Ribière--Polyak coefficient~\cite{polak69,polyak69}, one obtains variants of the Riemannian non-linear conjugate gradient method (RCG)~\cite[Algorithm~13]{absil2008}.
    These coefficients will be discussed in more detail in \cref{sec:coefficients}.

    Consider now the case of a parametrization $\tau: \Theta \to \cM$ of the model manifold.
    We then obtain a corresponding minimization problem for the function
    \begin{equation}
        g \coloneqq f \circ \tau: \Theta \to \R
    \end{equation}
    on the parameter manifold $\Theta$.
    As motivated in the introduction, instead of minimizing $g$ directly using the Riemannian momentum method on $\Theta$, our goal is to emulate the momentum method~\eqref{eq:momentum-on-manifold} of the model manifold $\cM$ on the parameter manifold $\Theta$.
    
    This requires a representation of the Riemannian gradient $\rgrad f(x_t)$ on $\Theta$.
    Let $x = \tau(\theta)$.
    The \emph{natural Riemannian gradient} of $f$ at $\theta \in \Theta$ \wrt the parametrization $\tau$ is given as a (possibly non-unique) tangent vector $\zeta \in T_\theta \Theta$ that solves
    \begin{equation}
        D\tau(\theta)^* D\tau(\theta)[\zeta] = \rgrad g (\theta) \, . \label{eq:def-ngrad}
    \end{equation}
    Here $D\tau(\theta)^* : T_x \cM \to T_{\theta} \Theta$ is the adjoint of $D\tau(\theta)$ with respect to the inner products on $T_{x} \cM$ and $ T_{\theta} \Theta$ determined by the Riemannian metrics on $\cM$ and $\Theta$.
    Any such vector $\zeta$ is denoted by $\ngrad g(\theta) = \ngrad(f \circ \tau) (\theta) \coloneqq \zeta$.
    Since we assumed $\tau$ to be a submersion it is guaranteed that there is always at least one such vector.
    Moreover, since $\rgrad g (\theta) = D \tau(\theta)^* \rgrad f(x)$ and $D \tau(\theta)^*$ is injective,~\cref{eq:def-ngrad} is equivalent to
    \begin{equation}
        D\tau(\theta)[\ngrad g (\theta)] = \rgrad f (x) \, ,\label{eq:ngrad-rgrad-def}
    \end{equation}
    which shows that the natural gradient represents the Riemannian gradient of $f$ on $\cM$ with respect to the given parametrization.
    Let $\rR_\theta: T_\theta \Theta \to \Theta$ denote a retraction on $\Theta$.
    Natural gradient descent on $\Theta$ is then described by the parameter update rule
    \begin{equation}
        \theta_{t+1} = \rR_{\theta_t}(- \gamma_t \ngrad g(\theta_t)) \, .
    \end{equation}
    By construction, this update rule matches in first order a Riemannian gradient step
    \begin{equation}
        x_{t+1} = \rR_{x_t}(-\gamma_t \rgrad f(x_t)) \,
    \end{equation}
    on $\cM$ at $x_t = \tau(\theta_t)$.
    In other words, it holds that $ \dist_\cM \bigl(\tau(\theta_{t+1}),\, x_{t+1}\bigr) = o(\gamma)$
    for $\gamma \to 0$, where $\mathrm{dist}_\cM$ denotes the Riemannian distance function on $\cM$; see~\eqref{eq:first-order-equivalence} below.
    This presentation of natural gradient descent followed~\cite{klug26}.
    
    In the same manner in which natural gradient descent is derived as a parametrized version of Riemannian gradient descent for $f: \cM \to \R$, a \emph{natural Riemannian momentum method} can be obtained by emulating the Riemannian momentum update rule~\eqref{eq:momentum-on-manifold} on $\cM$ on the parameter manifold $\Theta$. 
    For this, we represent general tangent vectors $p_t \in T_{x_t} \cM$ as $p_t = D\tau(\theta_t)[\zeta_t]$ for some (possibly non-unique) $\zeta_t \in T_{\theta_t} \Theta$, where we again assume that $x_t = \tau(\theta_t)$.
    Then, for emulating the update rule~\eqref{eq:momentum-on-manifold}, since $p_{t-1} = D\tau(\theta_{t-1})[\zeta_{t-1}]$, we need to find a tangent vector $\zeta_t \in T_{\theta_t} \Theta$ such that
	\begin{equation}
		D\tau(\theta_{t})[\zeta_{t}] 
		= p_{t} 
        = -\rgrad f(x_t) + \beta_t \T_{\tau(\theta_{t-1}) \to \tau(\theta_t)} (D\tau(\theta_{t-1})\zeta_{t-1}) \, .
		\label{eq:natural-descent-direction}
	\end{equation} 
	One option is to determine $\zeta_t$ component-wise by finding two tangent vectors $\xi_t, \chi_t \in T_{\theta_t} \Theta$ such that $D \tau(\theta_t)[\xi_t] = \rgrad f(x_t)$ and 
    \begin{equation}
        D \tau(\theta_t)[\chi_t] = \T_{x_{t-1} \to x_t} (p_{t-1}) \, , \label{eq:natural-transport-equation}
    \end{equation}
    and then setting $\zeta_t = -\xi_t + \beta_t \chi_t$.
    Note that by~\eqref{eq:ngrad-rgrad-def}, $\xi_t = \ngrad g(\theta_t)$ is just the natural gradient.
    
    In practice, the natural gradient can be computed by solving~\cref{eq:def-ngrad}.
    The computation of the momentum vector $\chi_t$ in~\eqref{eq:natural-momentum}, however, is more involved and depends on the concrete choice of transport map. 
    We can obtain $\chi_t$ for example as the minimum-norm solution of~\eqref{eq:natural-transport-equation} as
    \begin{equation}
        \chi_t 
        = \T_{\theta_{t-1} \to \theta_t}^\rN [\zeta_{t-1}]
        \coloneqq D\tau(\theta_t)^+ \T_{x_{t-1} \to x_t} (D\tau(\theta_{t-1})\zeta_{t-1}) \label{eq:natural-transport-map} \, .
    \end{equation}
    We call the map $\T_{\theta_{t-1} \to \theta_t}^\rN$ the \emph{natural transport map}.
    Similar to the natural gradient, the vector $\chi_t$ is usually not unique.
    It can more generally be obtained as a solution of
    \begin{equation}
         D\tau(\theta_t)^* D\tau(\theta_t) \chi_t =  D\tau(\theta_t)^* \T_{x_{t-1} \to x_t} (D\tau(\theta_{t-1})\zeta_{t-1}) \, . \label{eq:natural-transport-map-linear-system}
    \end{equation}
    Solving either equation does in general require access to $\T_{x_{t-1} \to x_t}$.
    For the somewhat simplest case where $\T_{x_{t-1} \to x_t}$ is the projection transport map this is, however, not directly necessary, as will be discussed in detail in the next section.
    For an arbitrary transport map, the natural Riemannian momentum method can be summarized as
	\begin{align}
		\begin{split}
			\theta_{t+1} 
			&= \rR_{\theta_t}(\gamma_t \zeta_t)\, ,\\
			\zeta_t 
			&= -\ngrad g(\theta_t) + \beta_t \chi_t \, ,\\
            D\tau(\theta_t)^* D\tau(\theta_t) \chi_t 
            &=  D\tau(\theta_t)^* \T_{\tau(\theta_{t-1}) \to \tau(\theta_t)} (D\tau(\theta_{t-1})\zeta_{t-1})\, . \label{eq:natural-momentum}
		\end{split}
	\end{align}
    
	By construction, one step of the natural momentum method~\eqref{eq:natural-momentum} on the parameter manifold~$\Theta$ is equivalent to Riemannian momentum~\eqref{eq:momentum-on-manifold} on the model manifold $\cM$ in first order. 
	To see this, fix $t$ and consider $\theta(\gamma) = \rR_{\theta_t}(\gamma \zeta_t)$ and $x(\gamma) = \rR_{x_t}(\gamma p_t)$.
    Note that $\tau(\theta(0)) = \tau(\theta_t) = x_t = x(0)$.
	  It holds that
	\begin{equation}
		\frac{\mathrm d}{\mathrm d \gamma} \tau(\theta(\gamma)) \big\rvert_{\gamma = 0} 
		= D\tau(\theta_t)[\zeta_t] 
		= p_t 
		= \frac{\mathrm d}{\mathrm d \gamma} x(\gamma) \big\rvert_{\gamma = 0} \, .
	\end{equation}
    Writing $\dist_\cM$ for the Riemannian distance function on $\cM$, it can be shown that
    \begin{equation}
        \dist_\cM \bigl(\tau(\theta(\gamma)),\, x(\gamma)\bigr) 
        = o(\gamma) \label{eq:first-order-equivalence}
    \end{equation}
    for $\gamma \to 0$ by expressing $\tau(\theta(\gamma))$ and $x(\gamma)$ in coordinates and using the fact that the Riemannian metric on $\cM$ is locally equivalent to the Euclidean metric.

    The Riemannian conjugate gradient (RCG) update on $\cM$ is obtained from \cref{eq:momentum-on-manifold} by choosing $\beta_t$ as one of the RCG coefficients.
    These coefficients usually depend on $\rgrad f(x_t)$ and objects from iteration $t-1$.
    In order to obtain a natural RCG method, these coefficients also have to be adequately adapted.
    This will be further discussed in \cref{sec:coefficients}.

    \subsection{Projection Transport}
    \label{sec:projection-transport}
    
    In this section we restrict ourselves to the case where both manifolds $\Theta$ and $\cM$ are embedded in a finite-dimensional Euclidean space.
    In particular, we assume that the Riemannian metrics on the manifolds are the embedded metrics of the ambient spaces.
    This applies to many applications and allows to derive particularly simple practical methods.
    The reason is that in this case a somewhat trivial choice for the transport map $\T_{x_{t-1} \to x_t}: T_{x_{t-1}} \cM \to T_{x_t} \cM$ is given by the orthogonal projection $\Proj_{T_{x_t} \cM}$ onto $T_{x_t} \cM$ (\wrt the Riemannian metric). 
    This map is called the \emph{projection transport}. 
    Since $x_t = \tau(\theta_t)$ and $\Im D\tau(\theta_t) = T_{x_t} \cM$ we obtain the formula
    \begin{equation}
        \T_{x_{t-1} \to x_t}(p) = \Proj_{T_{x_t} \cM}[p] = D\tau(\theta_t) D\tau(\theta_t)^+[p] \,  \label{eq:orthogonal-transport}
    \end{equation}
    for the projection transport. 
    Here, $D\tau(\theta)$ is interpreted as a map to the embedding space of $\cM$ and $D\tau(\theta_t)^+$ denotes the Moore--Penrose pseudo-inverse of $D\tau(\theta_t)$ with respect to the metrics.
    
    Computing the overall parameter descent direction $\zeta_t \in T_{\theta_t} \Theta$ in the natural momentum method~\eqref{eq:natural-momentum} requires the momentum vector $\chi_t \in T_{\theta_t}\Theta$ satisfying $D\tau(\theta_{t})[\chi_t] = \T_{x_{t-1} \to x_t}(p_{t-1})$.
    Using the projection transport and inserting $p_{t-1} = D\tau(\theta_{t-1})[\zeta_{t-1}]$, we obtain the linear equation
    \begin{equation}
        D\tau(\theta_{t})[\chi_t] = \Proj_{T_{x_t} \cM} D\tau(\theta_{t-1}) [\zeta_{t-1}] = D\tau(\theta_t) D\tau(\theta_t)^+ D\tau(\theta_{t-1}) [\zeta_{t-1}]\, . \label{eq:solution-of-ls}
    \end{equation}
    Thus, one solution to~\eqref{eq:solution-of-ls} is
    \begin{equation}
        \chi_t = D\tau(\theta_t)^+ D\tau(\theta_{t-1}) [\zeta_{t-1}] \, . \label{eq:chi-moore-penrose-solution}
    \end{equation}

    When $D\tau(\theta_t)$ is not injective, which we argue is usually the case, the solution to~\eqref{eq:solution-of-ls} is not unique. 
    In many instances, it may not be efficient or convenient to compute the particular Moore-Penrose solution~\eqref{eq:chi-moore-penrose-solution}.
    In general, solutions of~\eqref{eq:solution-of-ls} differ by elements in the null space of $D\tau(\theta_t)$ which by design only have a second-order influence per iteration.
    For the practical solution, we observe that, since $T_{x_t} \cM$ is the image of $D \tau(\theta_t)$, a vector $\chi_t \in T_{\theta_t} \Theta$ solves~\eqref{eq:solution-of-ls} if and only if it is a minimizer of $\norm{D \tau(\theta_t)[\chi] - D\tau(\theta_{t-1}) [\zeta_{t-1}]}^2_{x_t}$ on $T_{\theta_t} \Theta$. 
    This least-squares problem is in turn equivalent to the normal equation
    \begin{equation}
        (D\tau(\theta_{t})^\ast D\tau(\theta_{t}))[\chi_t] = D\tau(\theta_t)^\ast D\tau(\theta_{t-1}) \zeta_{t-1}\, , \label{eq:natural-transport-system}
    \end{equation}
    which we call the \emph{natural projection transport system}.
    It depends on $\cM$ only through the adjoint and can be easier to solve in practice, for instance using iterative methods.
    Note, however, that depending on the solver the solution will not necessarily be equal to the pseudo-inverse solution~\eqref{eq:chi-moore-penrose-solution}.

    \begin{remark}
        One could define the \emph{natural projection transport} map on $\Theta$ as a special case of \cref{eq:natural-transport-map} through
        \begin{equation}
            \T^\text{NP}_{\theta_t \to \theta_{t+1}}[\zeta] \coloneqq D\tau(\theta_{t+1})^+ D\tau(\theta_{t}) [\zeta] \, . \label{eq:natural-projection-transport-map}
        \end{equation}
        This map is a vector transport iff $\tau$ is also injective, \ie, iff $\tau$ is a diffeomorphism.
    \end{remark}
    
 	In summary, when using the projection transport~\eqref{eq:orthogonal-transport}, the natural Riemannian momentum update is given by
	\begin{align}
        \begin{split}
        	\theta_{t+1} 
    		&= \rR_{\theta_t}(\gamma_t \zeta_t ), \\
    		\zeta_t 
    		&= -\ngrad g(\theta_t) + \beta_t \chi_t,\\
    		(D\tau(\theta_{t})^\ast D\tau(\theta_{t})) [\chi_t] &= D\tau(\theta_t)^\ast D\tau(\theta_{t-1}) [\zeta_{t-1}] \, . \label{eq:natural-momentum-projection-transport}
        \end{split}
	\end{align}
    Note that since the natural gradient is computed by solving~\cref{eq:def-ngrad}, the system matrix $D\tau(\theta_t)^\ast D\tau(\theta_t)$ appears twice. 
    In cases where $\beta_t$ is constant or can at least be computed directly, this means the system could in theory be combined into the single linear system
    \begin{equation}
        (D\tau(\theta_{t})^\ast D\tau(\theta_{t}))[\zeta_t] = -\rgrad g(\theta_t) + \beta_t D\tau(\theta_t)^\ast D\tau(\theta_{t-1}) [\zeta_{t-1}] \, .
    \end{equation}
    Note that this will generally not be possible for the natural RCG method where $\beta_t$ depends on $\ngrad g(\theta_t)$.

    \begin{remark}\label{ex:natural-heavy-ball}
    The natural Riemannian momentum method with natural projection transport is closely related to the natural Heavy-Ball method proposed by Nouy and Somacal in~\cite{nouy26}, which combines the idea of the natural gradient with Heavy-Ball momentum. 
    Specifically the following update rule for parameters was proposed:
        \begin{align}
            \theta_{t+1} &= \rR_{\theta_t}(\zeta_t)\, ,\\
            \zeta_t &= - \alpha_t \ngrad g(\theta_t) + \sqrt{\frac{\alpha_t}{\alpha_{t-1}}} \tilde \beta_t \chi_t\, ,\\
           \chi_t &=  (D\tau(\theta_{t})^\ast D\tau(\theta_{t}))^+ D\tau(\theta_t)^* D\tau(\theta_{t-1}) [\zeta_{t-1}]\, .
        \end{align}
        It can be recovered from \eqref{eq:natural-momentum-projection-transport} by choosing $\gamma_t = \alpha_t$ and $\beta_t = (\alpha_t \alpha_{t-1})^{-1/2}\tilde \beta_t$ and using minimum-norm solutions. 
        The parameter $\tilde \beta_t$ is usually constant. For example, \citet{nouy26} choose $\tilde \beta_t = 0.5$ and $\alpha_t = \min(\frac{1}{\norm{\ngrad g(\theta_t)}}, 0.1)$ in their experiments. 
        We remark that they only consider parameters in a linear space $\Theta$ and implicitly use the projection transport.
    \end{remark}
	
	\subsection{Natural Conjugate Gradient Coefficients and Method}
    \label{sec:coefficients}
	
    The natural Riemannian conjugate gradient (naCG) method proposed in this work is obtained from \eqref{eq:natural-momentum-projection-transport} by choosing $\beta_t$ as one of the various natural (non-linear) conjugate gradient coefficients discussed in this section. 
    These coefficients are obtained from the gradient and natural gradient of the composed function $g$, and hence lead to a parameter-free momentum method based on the projection transport.
    In principle, depending on the application, one may consider other transport maps and take the more general iteration~\eqref{eq:natural-momentum} as a starting point.
    The formulas which include a transported vector would then, however, possibly be different to those presented in the following; here, we present the formulas for the projection transport only.
    A prototype algorithm for the proposed naCG method is given in \cref{algo:rncg-ideal}.
    The restart procedure will be elaborated on in \cref{sec:restart}.   

    \begin{algorithm}[t]
		\DontPrintSemicolon
		\SetAlgoLined
		\KwIn{$f: \cM \to \R$, Parameterization $\tau: \Theta \to \cM$, $g = f \circ \tau$, Initial point $\theta_{0} \in \Theta$}
		$t \leftarrow 0$\;
        $\zeta_0 = -\ngrad g(\theta_0)$\;
		\While{not converged}{
            Choose step-size $\gamma_t > 0$\;
			$\theta_{t+1} \leftarrow \rR_{\theta_t}\left(\gamma_t \zeta_t\right)$\;
            $t \leftarrow t + 1$\;
            \vspace*{1mm}
			Compute Riemannian gradient $\rgrad g(\theta_t)$\;
			Solve
			$\left(D\tau(\theta_t)^\ast D\tau(\theta_t)\right)[\ngrad g(\theta_t)] = \rgrad g(\theta_t)$\;
			Solve 
            $D\tau(\theta_t)^* D\tau(\theta_t)[\chi_t] =  D\tau(\theta_t)^* \T_{\tau(\theta_{t-1}) \to \tau(\theta_t)} (D\tau(\theta_{t-1})\zeta_{t-1})$\;
			Compute natural RCG coefficient $\beta_t$\;
			$\zeta_t \leftarrow -\ngrad g(\theta_t) + \beta_t \chi_t$\;
            \If{restart condition satisfied}{
            $\zeta_t \leftarrow -\ngrad g(\theta_t)$\;
            }
		}
		\Return $\theta_t$\;
		\caption{Natural Riemannian non-linear conjugate gradient (naCG) method  }
		\label{algo:rncg-ideal}
	\end{algorithm}
    
    The linear conjugate gradient method chooses the current descent direction conjugate, or orthogonal (with respect to the given inner product), to previous descent directions.
    While this is not directly possible in a non-linear or even Riemannian setting, the idea remains the same.
    Here, the "conjugacy" is determined by the coefficient $\beta_t$.
    Several different coefficients have been proposed for the nonlinear CG method in linear spaces and later also been transferred to the RCG method on manifolds.
    An overview is given in~\cite{sato22}.

    The goal of the naCG method is to emulate the RCG dynamics on the model manifold~$\cM$ implicitly through the correct dynamics on the parameter manifold $\Theta$ according to~\eqref{eq:natural-momentum}.
    To achieve this, naCG should use the coefficients $\beta_t$ from the manifold formulation $\cM$.
    However, the direct computation of these quantities requires elements and tangent vectors of $\cM$, in particular the Riemannian gradients of $f$ which are assumed to be unavailable.
    We therefore derive formulas for these RCG coefficients that depend only on elements of $\Theta$ and require as little additional computation as possible.
    These coefficients could then be called \emph{natural} RCG coefficients.

    \paragraph*{Fletcher--Reeves Coefficient.} The Riemannian adaption of the \emph{Fletcher--Reeves} (FR) coefficient~\cite{fletcher64} on the model manifold $\cM$ is given by
	\begin{equation}
		\beta_t^{\mathrm{FR}} = \frac{\inner{\rgrad f(x_t)}{\rgrad f(x_t)}_{x_t}}{\inner{\rgrad f(x_{t-1})}{\rgrad f(x_{t-1})}_{x_{t-1}}} \, .
	\end{equation}
	Since a direct computation would require knowledge of $\rgrad f(x_t)$ and $\rgrad f(x_{t-1})$, our aim is to derive a formula for $\beta_t^{\mathrm{FR}}$ that depends only on quantities on the parameter manifold $\Theta$.
	Recall that $D \tau(\theta_t)\ngrad g(\theta_t) = \rgrad f(x_t)$.
    For the numerator we hence get
    \begin{equation}
	\begin{aligned}
		\inner{\rgrad f(x_t)}{\rgrad f(x_t)}_{x_t} 
		&= \inner{D\tau(\theta_t)^\ast \rgrad f(x_t)}{\ngrad g(\theta_t)}_{\theta_t}\\
		&= \inner{\rgrad g(\theta_t)}{\ngrad g(\theta_t)}_{\theta_t}\, . \label{eq:grad-inner-product-as-ngrad}
	\end{aligned}
    \end{equation}
    An analogous formula holds for the denominator.
	Therefore the "natural" variant for $\beta_t^{\mathrm{FR}}$ on the parameter manifold $\Theta$ is
	\begin{equation}
		\beta_t^{\text{FR-N}}
		\coloneqq \frac{\inner{\rgrad g(\theta_t)}{\ngrad g(\theta_t)}_{\theta_t}}
		{\inner{\rgrad g(\theta_{t-1})}{\ngrad g(\theta_{t-1})}_{\theta_{t-1}}}\, .
	\end{equation}
    Note that by construction it holds that $\beta_t^{\text{FR-N}} = \beta_t^{\text{FR}}$.

    \paragraph*{Polak--Ribière--Polyak Coefficient.}
    We also derive a formula for the \emph{Polak--Ribière--Polyak} (PRP) coefficient \cite{polak69, polyak69}.
	The Riemannian adaptation of this coefficient on $\cM$ is given by
	\begin{equation}
		\beta_t^{\text{PRP}} = \frac{\inner{\rgrad f(x_t)}{\rgrad f(x_t) - \T_{x_{t-1} \to x_t}(\rgrad f(x_{t-1}))}_{x_t}}{\inner{\rgrad f(x_{t-1})}{\rgrad f(x_{t-1})}_{x_{t-1}}} \, .
	\end{equation}
    Compared to the FR coefficient the tangent vector 
    \begin{equation}
		\T_{x_{t-1} \to x_t}(\rgrad f(x_{t-1})) 
		= \T_{x_{t-1} \to x_t}(D\tau(\theta_{t-1}) [\ngrad g(\theta_{t-1})] ) \,
	\end{equation}
    on $T_{x_t} \cM$ appears additionally.
    The goal is to express it in the form $D\tau(\theta_t)[\delta_t]$, that is, solve the linear equation
    \begin{equation}
        D\tau(\theta_t)[\delta_t]= \T_{x_{t-1} \to x_t}(D\tau(\theta_{t-1})[\ngrad g(\theta_{t-1})]) \label{eq:delta-t-transport}
    \end{equation}
    for $\delta_t \in T_{\theta_t} \Theta$.
    When $\T_{x_{t-1} \to x_t}$ is the projection transport~\eqref{eq:orthogonal-transport}, one can state this system in parameter space only:
    \begin{equation}
        D\tau(\theta_t)[\delta_t]
		= D\tau(\theta_t) D\tau(\theta_t)^+ D\tau(\theta_{t-1}) [\ngrad g(\theta_{t-1})] \, . \label{eq:projection-transport-ngrad}
	\end{equation}
	It is not difficult to show that $\delta_t \in T_{\theta_t} \Theta$ satisfies~\eqref{eq:delta-t-transport} if and only if it is a solution of
	\begin{equation}
		D\tau(\theta_t)^\ast D\tau(\theta_t)[\delta_t] = D\tau(\theta_t)^\ast D\tau(\theta_{t-1}) [\ngrad g(\theta_{t-1})] \, . \label{eq:transport-normal-equation-ngrad}
	\end{equation}
	With that we obtain
	\begin{align}
		&\inner{\rgrad f(x_t)}{\rgrad f(x_t) - \T_{x_{t-1} \to x_t}(\rgrad f(x_{t-1}))}_{x_t}\\
		&= \inner{D\tau(\theta_t)[\ngrad g(\theta_t)]}{D\tau(\theta_t)[\ngrad g(\theta_t)] - D\tau(\theta_t)[\delta_t]}_{x_t}\\
		&= \inner{\ngrad g(\theta_t)}{D\tau(\theta_t)^\ast D\tau(\theta_t)[\ngrad g(\theta_t)] - D\tau(\theta_t)^\ast D\tau(\theta_t)[\delta_t]}_{\theta_t} \\
		&= \inner{\ngrad g(\theta_t)}{\rgrad g(\theta_t) - D\tau(\theta_t)^\ast D\tau(\theta_{t-1}) [\ngrad g(\theta_{t-1})]}_{\theta_t} \, .
	\end{align}
	Therefore the "natural" variant for $\beta_t^{\text{PRP}}$ is
	\begin{equation}
		\beta_t^{\text{PRP-N}} 
		\coloneqq \frac{\inner{\ngrad g(\theta_t)}{\rgrad g(\theta_t) - D\tau(\theta_t)^\ast D\tau(\theta_{t-1}) [\ngrad g(\theta_{t-1})]}_{\theta_t}}
		{\inner{\rgrad g(\theta_{t-1})}{\ngrad g(\theta_{t-1})}_{\theta_{t-1}}} \, .
	\end{equation}
    Again, by construction it holds that $\beta_t^{\text{PRP-N}} = \beta_t^{\text{PRP}}$.
    In practice, the PRP coefficient is oftentimes combined with a non-negativity condition, denoted PRP+.
    Here, one uses $\beta_t^\text{PRP+} = \max(0, \beta_t^\text{PRP})$.
    The according natural version is $\beta_t^\text{PRP-N+} \coloneqq \max(0, \beta_t^\text{PRP-N})$.

    \paragraph*{Other Coefficients.}
	Similar natural variants can also be derived for other coefficients.
    We provide an overview of some of the coefficients and their respective natural variants in \cref{tab:coefficients}.
    The derivation of the formulas is deferred to appendix \ref{app:derivation-coefficients}.
    The table includes the Hestenes--Stiefel (HS) coefficient \cite{hestenes52}, the Dai--Yuan (DY) coefficient \cite{dai99}, the Liu--Storey (LS) coefficient \cite{liu91} and the conjugate descent (CD) coefficient \cite{fletcher01}.
    Note that this list is not intended to be exhaustive. It merely reflects the coefficients listed in~\cite{sato22}.
    There are also a number of hybrid coefficients that combine two or more of the above-mentioned RCG coefficients.
    We do not discuss these coefficients here. However, their natural versions can be obtained in a straightforward way from the natural versions of the underlying RCG coefficients.

    \begin{table}[t]
\scriptsize
\scalebox{0.95}{
\renewcommand{\arraystretch}{1.5}
\hspace*{-3mm}
\begin{tabularx}{1.05\linewidth}{lll}
    \toprule
    & Riemannian coefficient on $\cM$ & natural Riemannian coefficient on $\Theta$ \\
    \midrule
    FR
    & 
    $\frac{\inner{\rgrad f(x_t)}{\rgrad f(x_t)}_{x_t}}{\inner{\rgrad f(x_{t-1})}{\rgrad f(x_{t-1})}_{x_{t-1}}}$
    & 
    $\frac{\inner{\rgrad g(\theta_t)}{\ngrad g(\theta_t)}_{\theta_t}}
	{\inner{\rgrad g(\theta_{t-1})}{\ngrad g(\theta_{t-1})}_{\theta_{t-1}}}$\\[9pt]
    PRP
    & 
    $\frac{\inner{\rgrad f(x_t)}{\rgrad f(x_t) - \T_{x_{t-1} \to x_t}(\rgrad f(x_{t-1}))}_{x_t}}
    {\inner{\rgrad f(x_{t-1})}{\rgrad f(x_{t-1})}_{x_{t-1}}}$
    & 
    $\frac{\inner{\ngrad g(\theta_t)}{\rgrad g(\theta_t) - D\tau(\theta_t)^\ast D\tau(\theta_{t-1}) [\ngrad g(\theta_{t-1})]}_{\theta_t}}
	{\inner{\rgrad g(\theta_{t-1})}{\ngrad g(\theta_{t-1})}_{\theta_{t-1}}}$ \\[9pt]
    HS
    & 
    $\frac{\inner{\rgrad f(x_t)}{\rgrad f(x_t) - T_{x_{t-1} \to x_t}(\rgrad f(x_{t-1}))}_{x_t}}
    {\inner{\rgrad f(x_t)}{T_{x_{t-1} \to x_t}(\eta_{t-1})}_{x_t} - \inner{\rgrad f(x_{t-1})}{\eta_{t-1}}_{x_{t-1}}}$
    & 
    $\frac{\inner{\ngrad g(\theta_t)}{\rgrad g(\theta_t) - D\tau(\theta_t)^\ast D\tau(\theta_{t-1}) [\ngrad g(\theta_{t-1})]}_{\theta_t}}
    {\inner{\ngrad g(\theta_t)}{D\tau(\theta_t)^*D\tau(\theta_{t-1}) [\zeta_{t-1}]}_{\theta_t} - \inner{\rgrad g(\theta_{t-1})}{\zeta_{t-1}}_{\theta_{t-1}}}$\\[9pt]
    DY 
    & 
    $\frac{\inner{\rgrad f(x_{t})}{\rgrad f(x_{t})}_{x_{t}}}{\inner{\rgrad f(x_t)}{T_{x_{t-1} \to x_t}(\eta_{t-1})}_{x_t} - \inner{\rgrad f(x_{t-1})}{\eta_{t-1}}_{x_{t-1}}}$
    & 
    $\frac{\inner{\rgrad g(\theta_t)}{\ngrad g(\theta_t)}_{\theta_t}}{\inner{\ngrad g(\theta_t)}{D\tau(\theta_t)^*D\tau(\theta_{t-1}) [\zeta_{t-1}]}_{\theta_t} - \inner{\rgrad g(\theta_{t-1})}{\zeta_{t-1}}_{\theta_{t-1}}}$ \\[9pt]
    LS
    & 
    $\frac{\inner{\rgrad f(x_t)}{\rgrad f(x_t) - T_{x_{t-1} \to x_t}(\rgrad f(x_{t-1}))}_{x_t}}{- \inner{\rgrad f(x_{t-1})}{\eta_{t-1}}_{x_{t-1}}}$
    & 
    $\frac{\inner{\ngrad g(\theta_t)}{\rgrad g(\theta_t) - D\tau(\theta_t)^\ast D\tau(\theta_{t-1}) [\ngrad g(\theta_{t-1})]}_{\theta_t}}
        {- \inner{\rgrad g(\theta_{t-1})}{\zeta_{t-1}}_{\theta_{t-1}}}$ \\[9pt]
    CD
    & 
    $\frac{\inner{\rgrad f(x_t)}{\rgrad f(x_t)}_{x_t}}{- \inner{\rgrad f(x_{t-1})}{\eta_{t-1}}_{x_{t-1}}}$ 
    & 
    $\frac{\inner{\rgrad g(\theta_t)}{\ngrad g(\theta_t)}_{\theta_t}}{- \inner{\rgrad g(\theta_{t-1})}{\zeta_{t-1}}_{\theta_{t-1}}}$\\
    \bottomrule
\end{tabularx}
}
\caption{An overview of the formulas for different Riemannian conjugate gradient coefficients on the model manifold $\cM$ and their natural versions on the parameter manifold $\Theta$, assuming transport by projection.
The table contains the coefficients: Fletcher--Reeves (FR) \cite{fletcher64}, Polak--Ribière--Polyak (PRP) \cite{polak69, polyak69}, Hestenes--Stiefel (HS) \cite{hestenes52}, Dai--Yuan (DY) \cite{dai99}, Liu--Storey (LS) \cite{liu91}, conjugate descent (CD) \cite{fletcher01}.
} 
\label{tab:coefficients}
\end{table}

    \subsection{Natural Restart Rules}
    \label{sec:restart}
    
	In practice, RCG is often equipped with a restart condition.
	When satisfied, the current descent direction is reset to the (natural) gradient before the retraction step, see \cref{algo:rncg-ideal}.
    There are several different conditions for restarting.
    One simple option is to restart every $n$ or $n+1$ iterations, where $n = \dim(\Theta)$, as suggested in \cite{fletcher64}.
	Another possibility is to restart when the current direction $\zeta_t$ is not a descent direction which is the case when
	\begin{equation}
		\inner{\rgrad f(x_t)}{p_t}_{x_t} \geq 0 \ . \label{eq:restart-non-descent}
	\end{equation}
    Again, we can formulate the condition in a way that does not require direct access to elements of $\cM$.
	  We have 
	\begin{align}
		\inner{\rgrad f(x_t)}{p_t}_{x_t} 
        &= \inner{D\tau(\theta_t)[\ngrad g(\theta_t)]}{D\tau(\theta_t)[\zeta_t]}_{x_t}\\
        &= \inner{D\tau(\theta_t)^\ast D\tau(\theta_t) [\ngrad g(\theta_t)]}{\zeta_t}_{\theta_t}\\
		&= \inner{\rgrad g(\theta_t)}{\zeta_t}_{\theta_t}\, ,
	\end{align}
    so condition~\eqref{eq:restart-non-descent} is equivalent to 
    \begin{equation}
        \inner{\rgrad g(\theta_t)}{\zeta_t}_{\theta_t} \geq 0 \, .\label{eq:restart-non-descent-natural}
    \end{equation}
	
	Another common restart rule is the sufficient-descent condition. A restart is performed if
    \begin{equation}
        \inner{\rgrad f(x_t)}{p_t}_{x_t} > -\alpha \inner{\rgrad f(x_t)}{\rgrad f(x_t)}_{x_t} \label{eq:sufficient-descent-condition}
    \end{equation}
    for fixed $\alpha > 0$.
    Note that this condition implies \eqref{eq:restart-non-descent} and can therefore be seen as a stronger alternative, preventing the current descent direction $p_t$ from becoming approximately orthogonal to the gradient.
    Using the above and \cref{eq:grad-inner-product-as-ngrad} we see that \eqref{eq:sufficient-descent-condition} holds if and only if
    \begin{equation}
         \inner{\rgrad g(\theta_t)}{\zeta_t}_{\theta_t} > -\alpha  \inner{\rgrad g(\theta_t)}{\ngrad g(\theta_t)}_{\theta_t} \, .
    \end{equation}
    
    Yet another option for restarting is to restart when 
    \begin{equation}
		\inner{\rgrad f(x_t)}{\T_{x_{t-1} \to x_t}(\rgrad f(x_{t-1}))}_{x_t}
			\geq \alpha \inner{\rgrad f(x_t)}{\rgrad f(x_t)}_{x_{t}} \, , \label{eq:restart-powell}
	\end{equation}
	where a typical value is $\alpha = 0.1$.
    This is the Riemannian adaption of the restart criterion suggested by \citet{powell77}.
	If $\T_{x_{t-1} \to x_t}$ is the projection transport, \cref{eq:restart-powell} holds iff
    \begin{equation}
		\inner{\ngrad g(\theta_t)}{D\tau(\theta_t)^* D\tau(\theta_{t-1}) \ngrad g(\theta_{t-1})}_{\theta_t}\geq \alpha \inner{\rgrad g(\theta_t)}{\ngrad g(\theta_t)}_{\theta_{t}}\, .\label{eq:natural-restart-powell}
	\end{equation}
    This follows from the same considerations as for the Polak--Ribière--Polyak coefficient in the previous section, in particular from \eqref{eq:transport-normal-equation-ngrad}.

	Similar ``natural'' variants could also be derived for other restart rules.

    \subsection{Equivalence to the RCG Method and Convergence Analysis}
    \label{sec:convergence}
  
    The natural Riemannian conjugate gradient method (naCG) is obtained from the more general natural Riemannian momentum method \eqref{eq:natural-momentum} by choosing $\beta_t$ as one of the RCG coefficients.
    By construction, the update rule of naCG on the parameter manifold $\Theta$ matches the RCG update on the model manifold $\cM$ in first order, see \cref{eq:first-order-equivalence}.
    This holds regardless of the employed retractions in both methods, but small differences may accumulate over time if the retractions do not match exactly, causing the methods to possibly deviate from each other over time. 
    For RCG, there are multiple global convergence results.
    In this section, we show that under assumptions similar to RCG, the naCG method also converges globally.
    The proof idea relies on the fact that the naCG search direction can be interpreted as an RCG search direction with respect to a different Riemannian (semi-)metric\footnote{By semi-metric we mean that the inner product on each tangent space $T_\theta \Theta$ is only positive semi-definite.} $\innerA{\cdot}{\cdot}_{\ast}$ on $\Theta$, which at $\theta \in \Theta$ is defined as 
    \begin{equation}\label{eq semi-metric}
        \inner{\zeta}{\xi}_{\ast,\theta} \coloneqq \inner{\zeta}{D\tau(\theta)^* D\tau(\theta) \xi}_\theta \, .
    \end{equation}
    \begin{lemma}
        \label{lem:grad-ngrad-new-norm}
        For all $\zeta \in T_\theta \Theta$, it holds that
        \begin{equation}
            \innerA{\ngrad g(\theta)}{\zeta}_{\ast,\theta} = \inner{\rgrad g(\theta)}{\zeta}_\theta \, .
        \end{equation}
    \end{lemma}
    \begin{proof}
        We have $\ngrad g(\theta) = (D\tau(\theta)^*D\tau(\theta))^+ \rgrad g(\theta) + \xi$ for $\xi \in \ker D\tau(\theta) = (\Im D\tau(\theta)^*)^\perp$.
        This implies $\inner{\xi}{D\tau(\theta)^*D\tau(\theta) \zeta} = 0$.
        We then get
        \begin{align}
            \innerA{\ngrad g(\theta)}{\zeta}_{\ast,\theta}
            &= \inner{(D\tau(\theta)^* D\tau(\theta))^+ \rgrad g(\theta) + \xi}{D\tau(\theta)^* D\tau(\theta) \zeta}_{\theta}\\
            &= \inner{\rgrad g(\theta)}{D\tau(\theta)^+ D\tau(\theta) \zeta}_\theta\\
            &= Dg(\theta)[D\tau(\theta)^+ D\tau(\theta) \zeta]\\
            &= Df(\tau(\theta)) \circ D\tau(\theta) D\tau(\theta)^+ D\tau(\theta)[\zeta]\\
            &= Df(\tau(\theta)) \circ D\tau(\theta)[\zeta]
            = Dg(\theta)[\zeta] 
            = \inner{\rgrad g(\theta)}{\zeta}_\theta \, ,
        \end{align}
        as asserted.
    \end{proof}
    The lemma implies $\innerA{\ngrad g(\theta)}{\zeta}_{\ast,\theta} = Dg(\theta)[\zeta]$, which means $\ngrad g(\theta)$ indeed represents a gradient \wrt the semi-metric $\innerA{\cdot}{\cdot}_{\ast}$. 
    It is convenient to introduce the notation
    \begin{equation}
        \norm{\zeta}_{\ast, \theta} \coloneqq \innerA{\zeta}{\zeta}_{\ast,\theta}^{1/2}
    \end{equation}
    for the induced semi-norm on $T_{\theta} \Theta$.
    The natural RCG coefficients can then be interpreted as classic RCG coefficients \wrt this different (semi-)norm.
    Considering, for example, the natural Fletcher--Reeves coefficient we have
    \begin{equation}
        \beta_t^{\text{FR-N}}
		  = \frac{\inner{\rgrad g(\theta_t)}{\ngrad g(\theta_t)}_{\theta_t}}
		{\inner{\rgrad g(\theta_{t-1})}{\ngrad g(\theta_{t-1})}_{\theta_{t-1}}}
        = \frac{\norm{\ngrad g(\theta_t)}_{\ast, \theta_t}^2}{\norm{\ngrad g(\theta_{t-1})}_{\ast, \theta_{t-1}}^2}\, , \label{eq:FR-N-new-metric}
    \end{equation}
    which holds because of Lemma~\ref{lem:grad-ngrad-new-norm}.

    It is not hard to see that $\innerA{\cdot}{\cdot}_{\ast}$ is a metric iff the map $\tau$ is also injective, that is, iff $\tau$ is a diffeomorphism.
    In this case, this makes naCG a Riemannian conjugate gradient method on $\Theta$ with a specific choice of transport map (the natural transport from \cref{eq:natural-transport-map}) and standard RCG convergence theory becomes available.
        
    For the general case where $\innerA{\cdot}{\cdot}_\ast$ is only a semi-metric it may seem likely that similar results still hold. However, the details are not immediately clear.
    We will show that a global convergence result can indeed be obtained by adapting an existing result for the Fletcher--Reeves coefficient to naCG.
    Similar results could in theory also be formulated for other coefficients in the same manner.
    For concreteness and simplicity, we assume in the following that the natural gradient and the natural transport map employ minimum-norm solutions.
    Here, we adapt Theorem 6.2 from~\cite{sato22} to naCG, which leads to the following result.
  
    \begin{theorem}
        \label{thm:fr-global-convergence naCG}
        Let the objective function $g: \Theta \to \R$ be bounded from below, 
        let $\rR_\theta$ be a retraction on $\Theta$ and $\T^\rN: T \Theta \to T \Theta$ be the natural transport map~\eqref{eq:natural-transport-map}.
        Let $\theta_t$ be the sequence generated by the naCG algorithm (\cref{algo:rncg-ideal}) with step sizes $\gamma_t$, search directions $\zeta_t = -\ngrad g(\theta_t) + \beta_t \chi_t$, and coefficients $\abs{\beta_{t}} \leq \beta_t^\text{FR-N}$.
        Assume that $\ngrad g(\theta_t)$ and $\chi_t$ are obtained as minimum-norm solutions to~\eqref{eq:def-ngrad} and~\eqref{eq:natural-transport-map-linear-system}, respectively, and that all search directions $\zeta_t$ are descent directions.
        Assume furthermore that:
        \begin{enumerate}[label=\upshape{(\arabic*)}]
            \item \label{ass:strong-wolfe} There exists $0 < c_1 < c_2 < 0.5$ such that the step sizes $\gamma_t$ satisfy the strong Wolfe conditions
            \begin{align}
                \hspace*{-3em} g(\rR_{\theta_t}(\gamma_t \zeta_t) )
                &\leq g(\theta_t) + c_1 \gamma_t \inner{\rgrad g(\theta_t)}{\zeta_t}_{\theta_t}\, , \label{eq:natural-armijo}\\
                \hspace*{-3em} \abs{\inner{\rgrad g(\rR_{\theta_t(\gamma_t\zeta_t)})}{\T^\rN_{\theta_t \to \rR_{\theta_t}(\gamma_t\zeta_t)}(\zeta_t)}_{\rR_{\theta_t}(\gamma_t\zeta_t)}}
                &\leq c_2 \abs{\inner{\rgrad g(\theta_t)}{\zeta_t}_{\theta_t}} \, . \label{eq:natural-strong-Wolfe}
            \end{align}
            \item \label{ass:gradient-bounded} There exists $L_g < \infty$ such that $\sup_{t \geq 0} \norm{\rgrad g(\theta_t)}_{\theta_t} \leq L_g$.
            \item \label{ass:lipschitz-not-lipschitz} There exists $L < \infty$ such that for all $t \geq 0$ and $\gamma \geq 0$, it holds that 
            \begin{equation}
                \abs{D(g \circ \rR_{\theta_t})(\gamma \frac{\zeta_t}{\norm{\zeta_t}_{\theta_t}})\left[\frac{\zeta_t}{\norm{\zeta_t}_{\theta_t}}\right] - D(g \circ \rR_{\theta_t})(0)\left[\frac{\zeta_t}{\norm{\zeta_t}_{\theta_t}}\right]} \leq L \gamma \, .
            \end{equation}
            \item \label{ass:transport-retraction-relation} For all $t$ it holds that
            \begin{equation}
                \norm{\T^\rN_{\theta_t \to \rR_{\theta_t}(\gamma_t\zeta_t)}(\zeta_t) - D\rR_{\theta_t}(\gamma_t \zeta_t)[\zeta_t]}_{\ast, \rR_{\theta_t}(\gamma_t \zeta_t)}
                \leq C (\gamma_t + \gamma_t^2)\norm{\zeta_t}_{\ast, \theta_t}^2 \, .
            \end{equation}
            \item \label{ass:contraction} For all $t$ it holds that
            \begin{equation}
                \norm{\T^\rN_{\theta_{t} \to \theta_{t+1}}(\zeta_{t})}_{\ast, \theta_{t+1}} \leq \norm{\zeta_t}_{\ast, \theta_t}.\label{eq:transport-spectrum-bounded-by-1}
            \end{equation}
        \end{enumerate}
        In addition, suppose that:
        \begin{enumerate}[label=\upshape{(\alph*)}]
            \item \label{ass:sv-bounded-below} The smallest positive singular value of $D\tau$ at the iterates $\theta_t$ is uniformly bounded from below, \ie there exists $\rho_1 > 0$ such that 
            \begin{equation}
                \inf_{t \geq 0} \sigma_\mathrm{min}^+(D\tau(\theta_t)) \geq \rho_1 \, .
            \end{equation}
            \item \label{ass:sv-bounded-above} The largest singular value of $D\tau$ at the iterates $\theta_t$ is uniformly bounded from above, \ie there exists $\rho_2 < \infty$ such that 
            \begin{equation}
                \sup_{t \geq 0} \sigma_\mathrm{max}(D\tau(\theta_t)) \leq \rho_2 \, .
            \end{equation}
        \end{enumerate}
        Then
        \begin{equation}
            \liminf_{t \to \infty} \norm{\rgrad g(\theta_t)}_{\theta_t} = 0 \, .
        \end{equation}
    \end{theorem}
    The condition $\abs{\beta_{t}} \leq \beta_t^\text{FR-N}$ also covers the restarting in \cref{algo:rncg-ideal}, as one then effectively uses $\beta_t = 0$.
    We also assumed that all $\zeta_t$ are descent directions.
    Although this might not be automatically the case, this can be ensured with an adequate restart rule, such as restart-on-non-descent \eqref{eq:restart-non-descent-natural}.
    Note that since $\tau$ is a submersion, $D\tau$ has constant rank $\dim(\cM)$ and hence always the same number of positive singular values. Thus $\sigma_\mathrm{min}^+(D\tau(\theta_t))$ always refers to the $\dim(\cM)$-th singular value. 
    The other assumptions also warrant further discussion, which will be conducted further below.

    The proof of Theorem~\ref{thm:fr-global-convergence naCG} is in many parts identical to the proof of Theorem 6.2 from \cite{sato22} and relies on the fact that the semi-metric $\innerA{\cdot}{\cdot}_{\ast, \theta_t}$ behaves like a Riemannian metric when restricted to $(\ker D\tau(\theta_t))^\perp$ (the orthogonal complement \wrt the original metric on $\Theta$).
    We reproduce the most important aspects of the proof here to demonstrate that it also works for naCG.
    We start by relating the Riemannian metrics on the subspace $(\ker D\tau(\theta_t))^\perp$.
    \begin{lemma}
        \label{lem:norm-equivalence}
        Let $\zeta \in (\ker D\tau(\theta_t))^\perp \subset T_{\theta_t} \Theta$ and assume \ref{ass:sv-bounded-below} and \ref{ass:sv-bounded-above}.
        Then it holds that
        \begin{enumerate}
            \item[\upshape (i)] 
            $\frac{1}{\rho_2} \norm{\zeta}_{\ast, \theta_t} 
            \leq \norm{\zeta}_{\theta_t} 
            \leq \frac{1}{\rho_1} \norm{\zeta}_{\ast, \theta_t}\, ,$
            \item[\upshape (ii)]
            $\rho_1 \norm{\ngrad g(\theta_t)}_{\ast, \theta_t} 
            \leq \norm{\rgrad g(\theta_t)}_{\theta_t} 
            \leq \rho_2 \norm{\ngrad g(\theta_t)}_{\ast, \theta_t}\, .$
        \end{enumerate}
    \end{lemma}
    \begin{proof}
    Note that $\ker D\tau(\theta_t)^\perp$ is an invariant subspace of the linear map $D\tau(\theta_t)^*D\tau(\theta_t)$ on which it has the spectral bounds $\rho_1^2$ and $\rho_2^2$. 
    \end{proof}

    For the proof of Theorem~\ref{thm:fr-global-convergence naCG} we require two intermediate results that were in similar form also stated in \cite{sato22}.
    \begin{lemma}[Proposition 6.1 from \cite{sato22} for $\innerA{\cdot}{\cdot}_\ast$]
        \label{lem:ngrad-inequalities}
        In the setting of Theorem~\ref{thm:fr-global-convergence naCG}, under assumption \ref{ass:strong-wolfe}, it holds that
        \begin{equation}
            -\frac{1}{1 - c_2} 
            \leq \frac{\innerA{\ngrad g(\theta_t)}{\zeta_t}_{\ast, \theta_t}}{\norm{\ngrad g(\theta_t)}^2_{\ast, \theta_t}}
            \leq - \frac{1 - 2c_2}{1 - c_2} \,
        \end{equation}
        and 
        \begin{equation}
            \norm{\ngrad g(\theta_t)}_{\ast, \theta_t} \leq \frac{1- c_2}{1 - 2 c_2} \norm{\zeta_t}_{\ast, \theta_t} \label{eq:ngrad-zeta-bound} \, .
        \end{equation}
    \end{lemma}
    \begin{proof}
        Because of Lemma~\ref{lem:grad-ngrad-new-norm}, assumption~\ref{ass:strong-wolfe} is equivalent to
        \begin{gather}
            g(\rR_{\theta_t}(\gamma_t \zeta_t) )
            \leq g(\theta_t) + c_1 \gamma_t \innerA{\ngrad g(\theta_t)}{\zeta_t}_{\ast, \theta_t}\, ,\\
            \abs{\innerA{\ngrad g(\rR_{\theta_t(\gamma_t\zeta_t)})}{\T^\rN_{\theta_t \to \rR_{\theta_t}(\gamma_t\zeta_t)}(\zeta_t)}_{\ast, \rR_{\theta_t}(\gamma_t\zeta_t)}}
            \leq c_2 \abs{\innerA{\ngrad g(\theta_t)}{\zeta_t}_{\ast, \theta_t}} \, .
        \end{gather}
        The claim now follows from the same computations as in the proof of Proposition 6.1 from \cite{sato22}.
        We note that the positive definiteness of the Riemannian metric is never required.
    \end{proof}
    
    \begin{theorem}[Zoutendijk's theorem, Theorem 5.3 from \cite{sato22} for $\innerA{\cdot}{\cdot}_\ast$]
        \label{thm:zoutendijk}
        In the setting of Theorem~\ref{thm:fr-global-convergence naCG}, under assumptions \ref{ass:strong-wolfe}--\ref{ass:transport-retraction-relation}, \ref{ass:sv-bounded-below} and \ref{ass:sv-bounded-above}, it holds that
        \begin{equation}
            \sum_{t = 0}^\infty \frac{\innerA{\ngrad g(\theta_t)}{\zeta_t}_{\ast, \theta_t}^2}{\norm{\zeta_t}^2_{\ast, \theta_t}} < \infty.
        \end{equation}
    \end{theorem}
    \begin{proof}
        We first show that assumptions  \ref{ass:strong-wolfe}--\ref{ass:lipschitz-not-lipschitz} also hold when replacing the metric $\inner{\cdot}{\cdot}$ with the semi-metric $\innerA{\cdot}{\cdot}_\ast$ and $\rgrad g(\theta_t)$ with $\ngrad g(\theta_t)$.
        In the proof of Lemma~\ref{lem:ngrad-inequalities} we have already seen that this is the case for assumption \ref{ass:strong-wolfe}.
        Lemma~\ref{lem:norm-equivalence}(ii) guarantees that $\norm{\ngrad g(\theta_t)}_\ast \leq \frac{L_g}{\rho_1}$ for all $t \geq 0$.        
        Furthermore, since $\zeta_t \in \ker D\tau(\theta_t)^\perp$, we have
        \begin{align}
            &\abs{D(g \circ \rR_{\theta_t})(\gamma \frac{\zeta_t}{\norm{\zeta_t}_{\ast, \theta_t}})\left[\frac{\zeta_t}{\norm{\zeta_t}_{\ast, \theta_t}}\right] - D(g \circ \rR_{\theta_t})(0)\left[\frac{\zeta_t}{\norm{\zeta_t}_{\ast, \theta_t}}\right]}\\
            &= \frac{\norm{\zeta_t}_{\theta_t}}{\norm{\zeta_t}_{\ast, \theta_t}} \abs{D(g \circ \rR_{\theta_t})(\gamma \frac{\norm{\zeta_t}_{\theta_t}}{\norm{\zeta_t}_{\ast, \theta_t}}\frac{\zeta_t}{\norm{\zeta_t}_{\theta_t}})\left[\frac{\zeta_t}{\norm{\zeta_t}_{\theta_t}}\right] - D(g \circ \rR_{\theta_t})(0)\left[\frac{\zeta_t}{\norm{\zeta_t}_{\theta_t}}\right]} \\
            &\leq \frac{\norm{\zeta_t}_{\theta_t}^2}{\norm{\zeta_t}_{\ast, \theta_t}^2} L \gamma
            \stackrel{\text{Lemma~\ref{lem:norm-equivalence}}}{\leq} \frac{L}{\rho_1^2} \gamma\, .
        \end{align}
        The claim now follows from the same calculations as in the proof of Theorem 5.3 from \cite{sato22}, in which the positive definiteness of the Riemannian metric is never required.
    \end{proof}

    We can now prove Theorem~\ref{thm:fr-global-convergence naCG}.
    To improve readability, we will omit the indices of the norms and metrics in the remainder of this section whenever they are clear from context.
    \begin{proof}[Proof of Theorem~\ref{thm:fr-global-convergence naCG}]
        We replicate the proof of Theorem 6.2 in \cite{sato22} for the semi-metric $\innerA{\cdot}{\cdot}_\ast$ and show that $\liminf_{t \to \infty} \norm{\ngrad g(\theta_t)}_{\ast} = 0$.
        The claim then follows from Lemma~\ref{lem:norm-equivalence}.
        
        From the definition of $\beta_t^\text{FR-N}$ it is clear that if $\ngrad g(\theta_{t_0}) = 0$ for some $t_0$, then $\ngrad g(\theta_t) = 0$ for all $t \geq t_0$.
        Lemma~\ref{lem:norm-equivalence} implies that then also $\rgrad g(\theta_t) = 0$ for all $t \geq t_0$.
        Arguing by contradiction, let us therefore assume that there exists $\epsilon > 0$ such that $\norm{\ngrad g(\theta_t)}_{\ast} \geq \epsilon$ for all $t \geq t_0$.
        Note that because of Lemma~\ref{lem:grad-ngrad-new-norm}, \cref{eq:natural-strong-Wolfe} implies
        \begin{equation}
            \abs{\innerA{\ngrad g(\rR_{\theta_t(\gamma_t\zeta_t)})}{\T^\rN_{\theta_t \to \rR_{\theta_t}(\gamma_t\zeta_t)}(\zeta_t)}_\ast}
            \leq c_2 \abs{\innerA{\ngrad g(\theta_t)}{\zeta_t}_\ast} \, . \label{eq:strong-wolfe-new-metric}
        \end{equation}
        With that, we have
        \begin{align}
            \norm{\zeta_t}^2_{\ast}
            &= 
            \norm{\ngrad g(\theta_t)}_{\ast}^2 - 2 \beta_t \innerA{\ngrad g(\theta_t)}{\T^\rN_{\theta_{t-1} \to \theta_{t}}(\zeta_{t-1})}_\ast
            + \beta_t^2 \norm{\T^\rN_{\theta_{t-1} \to \theta_{t}}(\zeta_{t-1})}_{\ast}^2 \\
            &\stackrel{\mathclap{\eqref{eq:transport-spectrum-bounded-by-1}}}{\leq} \ 
            \norm{\ngrad g(\theta_t)}_{\ast}^2 + 2 \abs{\beta_t} \abs{\innerA{\ngrad g(\theta_t)}{\T^\rN_{\theta_{t-1} \to \theta_{t}}(\zeta_{t-1})}_\ast}
            + \abs{\beta_t}^2 \norm{\zeta_{t-1}}_{\ast}^2 \\\
            &\stackrel{\mathclap{\eqref{eq:natural-strong-Wolfe}, \eqref{eq:strong-wolfe-new-metric}}}{\leq} \hspace{1.5em}
            \norm{\ngrad g(\theta_t)}_{\ast}^2 + 2 \beta_t^\text{FR-N} c_2 \abs{\innerA{\ngrad g(\theta_{t-1})}{\zeta_{t-1}}_\ast}
            + (\beta_t^\text{FR-N})^2 \norm{\zeta_{t-1}}_{\ast}^2 \\
            &\leq 
            \norm{\ngrad g(\theta_t)}_{\ast}^2 - 2 \beta_t^\text{FR-N} c_2 \innerA{\ngrad g(\theta_{t-1})}{\zeta_{t-1}}_\ast
            + (\beta_t^\text{FR-N})^2 \norm{\zeta_{t-1}}_{\ast}^2 \\
            &\leq 
            \norm{\ngrad g(\theta_t)}_{\ast}^2 + \frac{2 c_2}{1 - c_2} \beta_t^\text{FR-N} \norm{\ngrad g(\theta_{t-1})}_{\ast}^2
            + (\beta_t^\text{FR-N})^2 \norm{\zeta_{t-1}}_{\ast}^2\\
            &\stackrel{\mathclap{\eqref{eq:FR-N-new-metric}}}{=} \ 
            c \norm{\ngrad g(\theta_t)}_{\ast}^2 + (\beta_t^\text{FR-N})^2 \norm{\zeta_{t-1}}_{\ast}^2 \, 
        \end{align}
        where $c \coloneqq 1 + \frac{2 c_2}{1 - c_2}$.
        Since $\zeta_0 = -\ngrad g(\theta_0)$ and $c > 1$, this yields by induction
        \begin{align}
            \norm{\zeta_t}^2_{\ast}
            &< c \biggl( \norm{\ngrad g(\theta_t)}_{\ast}^2 + \sum_{j = 0}^{t-1} (\beta_t^\text{FR-N})^2 (\beta_{t-1}^\text{FR-N})^2 \cdots (\beta_{j+1}^\text{FR-N})^2 \norm{\ngrad g(\theta_j)}_{\ast}^2 \biggr) \\
            &\stackrel{\mathclap{\eqref{eq:FR-N-new-metric}}}{=} c \biggl( \norm{\ngrad g(\theta_t)}_{\ast}^2 + \norm{\ngrad g(\theta_t)}_{\ast}^4 \sum_{j = 0}^{t-1} \norm{\ngrad g(\theta_j)}_{\ast}^{-2} \biggr) \\
            &= c \norm{\ngrad g(\theta_t)}_{\ast}^4 \sum_{j = 0}^{t} \norm{\ngrad g(\theta_j)}_{\ast}^{-2}
            \leq  \norm{\ngrad g(\theta_t)}_{\ast}^4 (t+1) \frac{c}{\epsilon^2} \, .
        \end{align}
        With this and Lemma~\ref{lem:ngrad-inequalities} we get
        \begin{equation}
            \sum_{j = 0}^{t} \frac{\innerA{\ngrad g(\theta_j)}{\zeta_j}_\ast^2}{\norm{\zeta_j}^2_{\ast}}
            > \frac{\epsilon^2}{c} \sum_{j = 0}^{t} \frac{\innerA{\ngrad g(\theta_j)}{\zeta_j}_\ast^2}{\norm{\ngrad g(\theta_j)}^4_{\ast}} \frac{1}{j + 1}
            \geq \frac{\epsilon^2 (1 - 2 c_2)^2}{c (1 - c_2)^2} \sum_{j = 1}^{t+1} \frac{1}{j} \stackrel{t \to \infty}{\longrightarrow} \infty \, .
        \end{equation}
        This means the left side also diverges, which contradicts Theorem~\ref{thm:zoutendijk}.
        It must thus hold that $\liminf_{t \to \infty} \norm{\ngrad g(\theta_t)}_{\ast, \theta_t} = 0$, as desired.
    \end{proof}

    \paragraph{Discussion of Assumptions.} 
    Let us discuss the many assumptions in Theorem~\ref{thm:fr-global-convergence naCG} in more detail.
    Assumptions~\ref{ass:strong-wolfe} and~\ref{ass:gradient-bounded} are standard assumptions for showing convergence of many Riemannian optimization algorithms.
    Assumption \ref{ass:gradient-bounded} is for example ensured if the gradient $\rgrad f(x)$ is bounded on the sublevel set $\{x: f(x) \leq f(x_0)\}$ and the spectral bound~\ref{ass:sv-bounded-above} holds, since the Armijo condition~\eqref{eq:natural-armijo} guarantees that the sequence $f(x_t) = f(\tau(\theta_t))$ is non-increasing.
    Assumption \ref{ass:lipschitz-not-lipschitz} is weaker than the condition that $\rgrad (g \circ \rR_\theta)$ is Lipschitz continuous.
    Usually, assumptions \ref{ass:gradient-bounded}, \ref{ass:lipschitz-not-lipschitz}, \ref{ass:sv-bounded-below} and \ref{ass:sv-bounded-above} can be satisfied if $\Theta$ is compact and gradients are continuous.
    For non-compact manifolds, determining whether the assumptions hold can be a problem in practice.
    We do not investigate this common difficulty here, as it is not a problem unique to naCG.
    We also refer to \cite[Section~ 5.1]{sato22} for a more comprehensive discussion of assumption \ref{ass:lipschitz-not-lipschitz}.
    
    Concerning assumption~\ref{ass:contraction}, we can show that it always holds for the natural projection transport map.
    \begin{proposition}
        \label{pro:natural-projection-transport-contraction}
        The natural projection transport map \eqref{eq:natural-projection-transport-map} satisfies assumption \ref{ass:contraction}.
    \end{proposition}
    \begin{proof}
        For all $\zeta \in \T_{\theta_{t-1}} \Theta$ it holds that
        \begin{align}
            \norm{D\tau(\theta_t)^+ D\tau(\theta_{t-1}) [\zeta]}_{\ast, \theta_t}
            &= \norm{D \tau(\theta_t) D\tau(\theta_t)^+ D\tau(\theta_{t-1}) [\zeta]}_{\tau(\theta_t)}\\
            &= \norm{\Proj_{T_\tau(\theta_t) \cM} D\tau(\theta_{t-1}) [\zeta]}_{\tau(\theta_t)}\\
            &\leq \norm{D\tau(\theta_{t-1}) [\zeta]}_{\tau(\theta_{t-1})}
            = \norm{\zeta}_{\ast, \theta_{t-1}} \, ,
        \end{align}
        which proves the claim.
    \end{proof}
    Assumption \ref{ass:transport-retraction-relation} is more intricate.
    It requires that the natural transport map is not too different from the differentiated retraction, which of course depends on the concrete choice of retraction.
    For the natural projection transport on \emph{linear} spaces $\Theta$ equipped with the canonical retraction, we can show that it is fulfilled under mild assumptions on $D\tau$.
    \begin{proposition}
        Let $\Theta$ be a linear space equipped with the canonical retraction $R_\theta(\zeta) = \theta + \zeta$.
        If \ref{ass:sv-bounded-below} holds and there is a constant $C > 0$ such that for all $t \geq 0$
        \begin{equation}
           \norm{D\tau(\theta_{t}) - D\tau(\theta_{t+1})}_2 \leq C \norm{\theta_t - \theta_{t+1}} \, , \label{eq:parametrization-lipschitz}
        \end{equation}
        then the natural projection transport map $T^\text{NP}$ satisfies assumption~\ref{ass:transport-retraction-relation}.
    \end{proposition}
    \begin{proof}
        Note that here, $D R_\theta(\eta) = \id$ and $\theta_{t+1} = \theta_t + \gamma_t \zeta_t$.
        Let $\Proj \coloneqq \Proj_{T_{\tau(\theta_{t+1})} \cM}$ denote the projector onto $T_{\tau(\theta_{t+1})} \cM$.
        We have
        \begin{align}
            \norm{D\tau(\theta_{t+1})^+ D\tau(\theta_{t}) \zeta_t - D R_\theta(\gamma_t \zeta_t)[\zeta_t]}_*
            &= \norm{D\tau(\theta_{t+1}) D\tau(\theta_{t+1})^+ D\tau(\theta_{t}) \zeta_t - D\tau(\theta_{t+1})\zeta_t}\\
            &= \norm{\Proj (D\tau(\theta_{t}) - D\tau(\theta_{t+1})) \zeta_t}\\
            &\leq \norm{\Proj}_2 \norm{D\tau(\theta_{t}) - D\tau(\theta_{t+1})}_2 \norm{\zeta_t}\\
            &\leq C \norm{\theta_t - \theta_{t+1}} \norm{\zeta_t}
            \leq C \gamma_t \norm{\zeta_t}^2 
            \leq \frac{C}{\rho_1^2} \gamma_t \norm{\zeta_t}_*^2\, ,
        \end{align}
        which proves the claim.
    \end{proof}
    Note that the property \eqref{eq:parametrization-lipschitz} is weaker than the property that $D\tau: \Theta \to L(T \Theta, T \cM)$ is Lipschitz continuous.
    
    We conclude the section by discussing Theorem~\ref{thm:fr-global-convergence naCG} for a simple but instructive example.
    \begin{example}
        \label{ex:sphere-ellipse}
        Let $B \in \R^{n \times n}$ be symmetric positive definite and consider the ellipsoid given by
        \begin{equation}
            \cM \coloneqq \{x \in \R^n: x^\T B x = 1\} \, .
        \end{equation}
        Consider the parametrization of the model manifold $\cM$ through the standard Euclidean unit sphere $\Theta \coloneqq S^{n-1} = \{x \in \R^n: x^\T x = 1\}$
        as a submanifold of $\R^n$ with the parametrization map
        \begin{equation}
            \tau: \Theta \to \cM \, , \quad
            \tau(\theta) = B^{-1/2} \theta \, .
        \end{equation}
        Here, $B^{-1/2}$ denotes the (symmetric) matrix square root of $B^{-1}$.
        Since $S^{n-1}$ is compact, assumptions \ref{ass:gradient-bounded}, \ref{ass:lipschitz-not-lipschitz}, \ref{ass:sv-bounded-below} and \ref{ass:sv-bounded-above} are automatically fulfilled.
        Using adequate step sizes and the natural projection transport map ensures \ref{ass:strong-wolfe} and \ref{ass:contraction}, see Proposition \ref{pro:natural-projection-transport-contraction}.
        We equip $\Theta$ with the projection retraction defined as
        \begin{equation}
            \rR_\theta(\zeta) = \frac{\theta + \zeta}{\norm{\theta + \zeta}} \, .
        \end{equation}
        It can be shown that
        \begin{equation}
            D\rR_\theta(\xi)[\zeta] = \frac{1}{\norm{\theta + \xi}} \Proj_{T_{\rR_\theta(\xi)} \Theta}(\zeta) \, ,
        \end{equation}
        see \eg \cite[Example 4.5]{sato22}.
        In Appendix~\ref{app:transport-map-retraction-sphere} we show that
        \begin{align}
            \norm{D\tau(\theta_{t+1})^+ D\tau(\theta_{t}) \zeta_t - D \rR_\theta(\gamma_t \zeta_t)[\zeta_t]}_*
            \leq \left(\frac{0.22 \cdot \rho_2}{\rho_1^2} + \frac{1}{\rho_2}\right) \gamma_t \norm{\zeta_t}_\ast^2 
        \end{align}
        holds, which implies assumption \ref{ass:transport-retraction-relation}.
        We conclude that in this setting the naCG method with projection transport and Fletcher--Reeves coefficient converges globally.
    \end{example}

	\section{Numerical Experiments}
    \label{sec:experiments}

    In this section we examine naCG in numerical experiments for different model applications.
    Our main goal is to illustrate the theoretical findings
    and to demonstrate its effectiveness compared to other variants of Riemannian CG and momentum methods.
    The numerical experiments are implemented in Julia, primarily with the libraries \texttt{Manopt.jl}~\cite{bergmann2022} and \texttt{Manifolds.jl}~\cite{axen2023}.
    The code is available at~\href{https://github.com/NKlug/natural-cg}{\texttt{github.com/NKlug/natural-cg}}.

    \paragraph*{Comparison with Quasi-natural Riemannian Conjugate Gradient Methods.}
	In our experiments, we compare the proposed naCG method with a variant suggested previously~\cite{gonzalez06,honkela08,halla25} for the case where $\Theta$ is a flat space.
    In this variant, the update for $\zeta_t$ in \cref{algo:rncg-ideal} is replaced with
	\begin{equation}
		\zeta_t \leftarrow -\ngrad g(\theta_t) + \beta_t \zeta_{t-1}\, . \label{eq:CNG-update-flat}
	\end{equation}
    That is, the method uses the natural gradient, but not the ``natural'' version of the momentum vector and the coefficient which both would take into account the effect of the parametrization at the new iterate.
    While this formulation is a priori only possible for flat $\Theta$, it can be easily adapted to the Riemannian setting by using
    \begin{equation}
		\zeta_t \leftarrow -\ngrad g(\theta_t) + \beta_t \T_{\theta_{t-1} \to \theta_{t}}(\zeta_{t-1})\, , \label{eq:CNG-update-Riemannian}
	\end{equation}
    where $T_{\theta_{t-1} \to \theta_{t}}: T_{\theta_{t-1}} \Theta \to T_{\theta_{t}} \Theta$ is again a transport map on $\Theta$. Here the coefficient $\beta_t$ is the ``regular'' RCG coefficient on $\Theta$ and importantly not one of the natural variants discussed in \cref{sec:coefficients}.
    For example, when just using the projection transport with respect to a sufficiently simple Riemannian metric on $\Theta$, a potential advantage of the update rule~\eqref{eq:CNG-update-Riemannian} is that it requires solving only one linear system (for computing the natural gradient) instead of two as in our proposed naCG method. 
    This may lead to a speedup in terms of computing time per iteration.
    The variant~\eqref{eq:CNG-update-Riemannian} could be called ``conjugate natural gradient descent'' as opposed to our ``natural conjugate gradient descent''.
    However, we will follow the terminology already used in~\cite{nouy26} and call the algorithm with update rule~\eqref{eq:CNG-update-Riemannian} \emph{quasi-natural Riemannian conjugate gradient} (QnaCG) method.
   
    Note that in cases where $D\tau(\theta_t) \approx D\tau(\theta_{t+1})$, we have
    \begin{equation}
        \chi_t = D \tau(\theta_t)^+ D \tau(\theta_{t-1}) \zeta_{t-1} \approx \zeta_{t-1} \, .
    \end{equation}
    In this sense, update rule \eqref{eq:CNG-update-flat} can be interpreted as an approximation to naCG with natural projection transport, at least in flat parameter spaces.
    However, for this approximation, we do not have immediate convergence results such as Theorem~\ref{thm:fr-global-convergence naCG} and generally expect worse convergence than for naCG.
    For example, when $\cM$ has high curvature at $\tau(\theta_t)$, the tangent spaces change quickly and we expect \eqref{eq:CNG-update-flat} to yield a bad approximation to the true RCG descent direction. This can be confirmed in some of our experiments.

    \paragraph*{Step Sizes.}
    Theorem~\ref{thm:fr-global-convergence naCG} assumes that the step sizes satisfy the strong Wolfe conditions.
    It turns out that in practice, ensuring the Armijo condition~\eqref{eq:natural-armijo} is often enough for convergence.
    In the following two experiments (Sections~\ref{sec:experiment-ellipsoid} and \ref{sec:experiment-tensor}), we therefore use the computationally cheaper Armijo line search with contraction factor $0.4$, sufficient-decrease parameter $10^{-4}$ and a maximum of $10$ steps.
    In the third experiment (Section~\ref{sec:experiment-pinn}), we do not use a line search and instead determine the step size using (natural) gradient clipping, see below.
    
    \subsection{Quadratic Form Minimization on an Ellipsoid}
    \label{sec:experiment-ellipsoid}
    
    In a first experiment, we aim to investigate the differences between RCG, natural gradient descent (naGD), naCG and QnaCG in the simple but instructive setting of Example~\ref{ex:sphere-ellipse}.
    In particular, we consider minimizing a quadratic form on an ellipsoid.

    Let $B \in \R^{n \times n}$ be symmetric positive definite.
    Consider the ellipsoid ${\cM \coloneqq \{x \in \R^n: x^\T B x = 1\}}$ with the parametrization 
    \begin{equation}
        \tau: \Theta \to \cM \, , \qquad
        \tau(\theta) = B^{-\frac{1}{2}} \theta \, ,
    \end{equation}
    through the sphere $\Theta \coloneqq S^{n-1} = \{x \in \R^n: x^\T x = 1\}$, as discussed in Example~\ref{ex:sphere-ellipse}.
    We consider the quadratic objective function 
    \begin{equation}
        f: \cM \to \R\, , \qquad 
        x \mapsto x^\T A x \, ,
    \end{equation}
    where $A \in \R^{n \times n}$ is also symmetric positive definite.
    Minimizing $f$ on $\cM$ is equivalent to the algebraic problem of finding the smallest generalized eigenvalue of the pencil $Ax = \lambda B x$.
    When $A$ is positive definite, this also relates to the analytical problem of finding the ground state energy (given by $A$) under a certain metric (inner product) given by $B$.

    Our goal is to compare standard RCG, natural RCG (naCG) and quasi-natural RCG (QnaCG) on $\Theta$ in a setting where it is beneficial to use the natural gradient as compared to the standard Riemannian gradient.
    Consider $C \coloneqq B^{-\frac{1}{2}} A B^{-\frac{1}{2}}$.
    Optimizing $f$ on $\cM$ with the parametrization~$\tau$ means minimizing
    \begin{equation}
        g(\theta) = (f \circ \tau) (\theta) = \theta^\T B^{-\frac{1}{2}} A B^{-\frac{1}{2}} \theta = \theta^\T C \theta
    \end{equation}
    on the sphere $S^{n-1}$.
    To create a scenario where using the standard Riemannian gradient method for $\theta$ can be expected to perform poorly due to the parametrization, we choose $A$ and $B$ in such a way that $C$ has a small spectral gap at the minimal eigenvalue.
    Furthermore, in order to highlight the difference between naCG and QnaCG we further choose $B$ in such a way that the minimizer of $f$ lies in a region of high curvature.
    In particular, the matrix $B$ should have a large condition number which implies high sensitivity of the parametrization $\tau$ in the corresponding directions.
    In such a case, we expect the difference between (natural) RCG and QnaCG to be particularly pronounced.
    To simplify the design of such a scenario, we choose $A$ and $B$ jointly diagonalizable with prescribed eigenvalues as follows.

    Let $\kappa_A, \kappa_B \geq 1$, $V \in \R^{n \times n}$ be orthogonal and $A = V \diag(q_A^{k - n})_{k = 1, \ldots, n} V^\T$ for $q_A \coloneqq \sqrt[n-1]{\kappa_A}$.
    That is, $A$ has exponentially decaying eigenvalues between $1$ and $\kappa_A^{-1}$ and thus spectral condition number $\cond(A) = \kappa_A$.
    We further choose $q_B \coloneqq \sqrt[2(n-4)]{\kappa_B}$ and
    \begin{equation}
        B = V \diag((q_B^{k - 4})_{k = 4, \ldots, n}, \kappa_B^{-0.5}, \kappa_B^{-0.5}, \kappa_B^{-0.5}) V^\T \, .
    \end{equation}
    With this choice, the matrix $B$ has $n-3$ exponentially decaying eigenvalues and $\cond(B) = \kappa_B$.
    The three eigenvalues $\kappa_B^{-0.5}$ guarantee that the minimizer $\theta^\ast$ lies in a region of high curvature of the ellipsoid.
    If $n \geq 4$, $C$ has a smaller spectral gap than $A$ and the optimal point is $\theta^\ast = v^1$ with $g(\theta^\ast) = \kappa_A^{-1}$, where $v^1$ is the first column of $V$.

    In the experiments, we use the projection retraction and the natural projection transport.
    We briefly discuss the linear systems for the natural gradient and projection transport.
    The Riemannian gradient of $g$ at $\theta_t$ is given by
    \begin{equation}
        \rgrad g(\theta_t) = 2(I - \theta_t \theta_t^\T) C \theta_t \, .
    \end{equation}
    Since $D\tau(\theta_t)[\zeta] = B^{-\frac{1}{2}} \zeta = B^{-\frac{1}{2}} (I - \theta_t \theta_t^\T) \zeta$ for $\zeta \in T_{\theta_t} \Theta$, this means that the natural gradient is the solution $\xi_t =  \ngrad g(\theta_t)$ of the linear equation
    \begin{equation}
        (I - \theta_t \theta_t^\T) B^{-1} (I - \theta_t \theta_t^\T) \xi_t = 2(I - \theta_t \theta_t^\T)C \theta_t \, .
    \end{equation}
    We observed that in practice regularization is necessary for solving these linear systems.
    We use Tikhonov regularization and add $\mu I$ to the system matrix with $\mu = 10^{-4}$, resulting in the system
    \begin{equation}
        \left((I - \theta_t \theta_t^\T) B^{-1} (I - \theta_t \theta_t^\T) + \mu I \right)\xi_t = 2(I - \theta_t \theta_t^\T) C \theta_t \, .
    \end{equation}
    The regularized natural projection transport system is obtained similarly and reads
    \begin{equation}
        \left((I - \theta_t \theta_t^\T) B^{-1} (I - \theta_t \theta_t^\T)  + \mu I \right)\chi_t = (I - \theta_t \theta_t^\T) B^{-1} (I - \theta_{t-1} \theta_{t-1}^\T) \zeta_{t-1} \, .
    \end{equation}
    
    \begin{figure}[t]
    \includegraphics[width=0.49\linewidth]{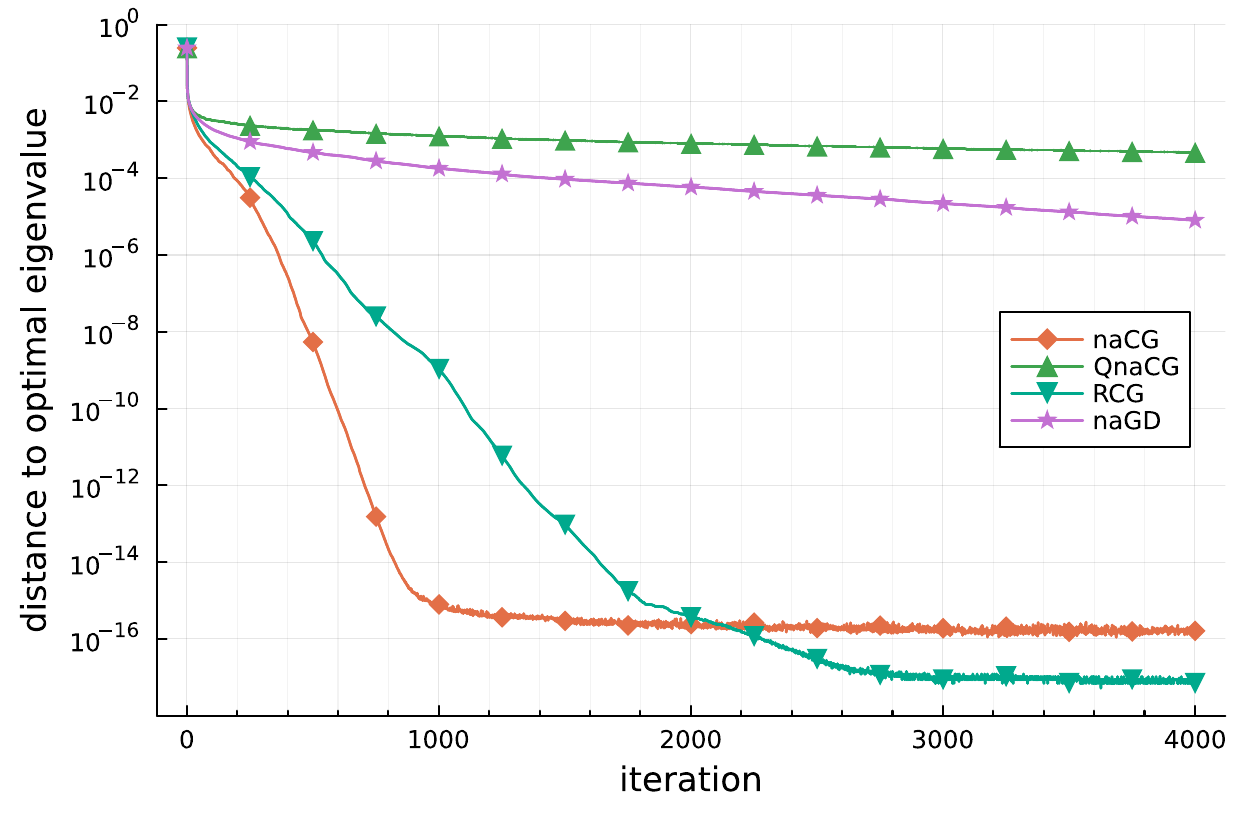}
    \includegraphics[width=0.49\linewidth]{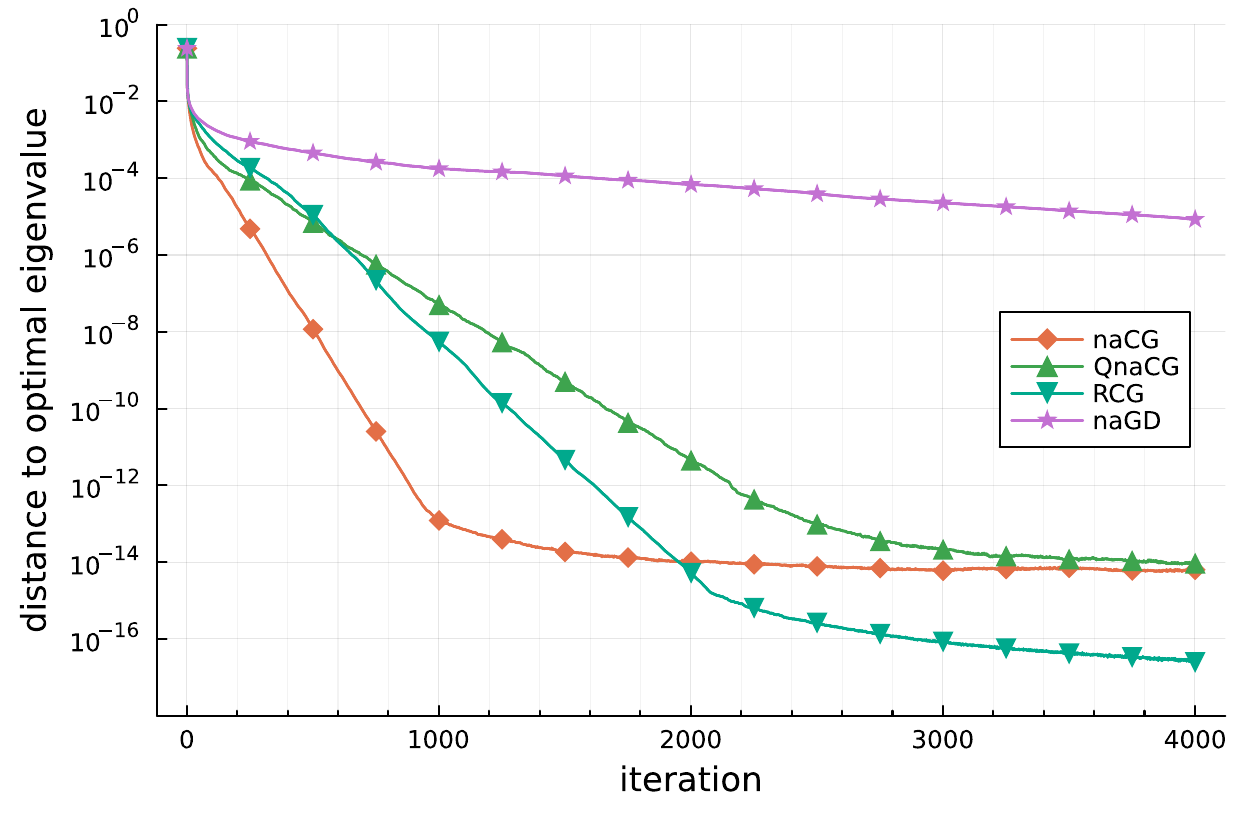}
    \caption{
        Quadratic form minimization on an ellipsoid parametrized through the sphere with naCG and quasi-natural RCG (QnaCG),  RCG, and natural gradient descent (naGD) for a matrix of size $n = 100$ using the FR coefficient (left) and PRP+ coefficient (right). The plots show the median difference between the cost function and the optimum eigenvalue of $100$ runs with random initial points.
    }
    \label{fig:rayleigh-quotient}
\end{figure}

    We conduct experiments for the FR and PRP+ coefficients for $n = 100$ and $\kappa_A = \kappa_B = 100$.
    The initial point $\theta_0$ is chosen by sampling from a normal distribution and normalizing.
    As an initial guess for the line search we use the optimal step size of an unconstrained model of $g$ around $\theta_t$, that is,
    \begin{equation}
        \gamma_t = \argmin_{\gamma} g(\theta_t + \gamma \zeta_t) = -\frac{\zeta_t^\T C \theta_t^{}}{\zeta_t^\T C \zeta_t^{}}\, .
    \end{equation}
    Note that $\gamma_t$ is positive exactly when $\zeta_t$ is a descent direction, since $\zeta_t^\T C \theta_t^{} = \frac{1}{2} \zeta_t^\T \grad g(\theta_t) = \frac{1}{2} \zeta_t^\T \rgrad g(\theta_t)$.
    A restart is performed on non-descent using the criterion in \cref{eq:restart-non-descent}.
    We stop the algorithm after 4000 iterations.
    The plots in \cref{fig:rayleigh-quotient} show the median difference between the energy $g(\theta_t)$ at the current iterate and the optimum value $\lambda^*$ (the minimal eigenvalue of $C$) of $100$ different initial points, that is, the median of the quantities
    \begin{equation}
        \abs{g(\theta_t) - \lambda^*}
        = \abs{\tau(\theta_t)^\T A \tau(\theta_t) - \lambda^*} \, .
    \end{equation}
    It can be observed that naCG converges fastest out of all methods in terms of the number of iterations.
    Compared to RCG, naCG does not quite reach machine precision.
    This is likely because of the linear systems for the natural gradient and natural transport equation that cannot be solved exactly.
    In fact, the gap to machine precision is around $\cond(B) = 100$ which is the condition number of the respective linear systems.
    
    It can furthermore be observed that naCG performs better than QnaCG which is what is expected in settings where the minimizer on $\cM$ lies in a region of high curvature.
    It is also notable that the performance of QnaCG differs significantly between the two different coefficients whereas naCG is less affected by the choice.
    
    \subsection{Tensor Completion in Low-Rank Tucker Format}
    \label{sec:experiment-tensor}
    
    The naCG method on the parameter manifold $\Theta$ is in first order equivalent to RCG on the model manifold $\cM$, see \eqref{eq:first-order-equivalence}.
    In order to examine this relation experimentally we consider the tensor completion problem, which is a well studied scenario in which an RCG algorithm can be directly applied on the model manifold $\cM$.
    A prominent example for such an algorithm is the \emph{geomCG} method for tensor completion in low-rank Tucker format~\cite{kressner14}, which was initially proposed for low-rank matrix completion~\cite{vandereycken13}.
    This RCG method works directly on the manifold of fixed-rank Tucker tensors, which hence takes the role of the model manifold $\cM$ in our setting.
    The fixed-rank Tucker manifold can be explicitly parametrized by a multilinear map $\tau: \Theta \to \cM$. 
    The aim of the following experiment is to examine in which way the proposed naCG method on $\Theta$ replicates RCG on the manifold $\cM$ in practice. 
    We also compare with the natural Heavy-Ball (naHB) method from~\cite{nouy26} (see Remark~\ref{ex:natural-heavy-ball}) in order to investigate if naCG can provide a parameter-free alternative to naHB, in the sense that one does not have to choose the parameters $\beta$ and $\alpha$ manually. 
    We also compare with QnaCG.
    
    To state the setup in more detail, let $n_1, \ldots, n_d \in \N$, $\Omega \subset [n_1] \times \cdots  \times [n_d]$ be the set of observed entries and
    \begin{equation}
        \Proj_\Omega: \R^{n_1 \times \cdots \times n_d} \to \R^{n_1 \times \cdots \times n_d}\, , \quad
        \Proj_\Omega(X) = \begin{cases}
            X_{i_1, \ldots, i_d} &\text{if } (i_1, \ldots, i_d) \in \Omega\, ,\\
            0   &\text{otherwise}
        \end{cases}
    \end{equation}
    be the masking operator.
    The tensor completion problem asks for recovering a given tensor $A \in \R^{n_1 \times \cdots \times n_d}$ from its observed entries $\Proj_\Omega(A)$. 
    This requires additional assumptions. 
    Let $\cM = \{X \in \R^{n_1 \times \cdots \times n_d}: \rank(X) = (r_1, \ldots, r_d)\}$ denote the manifold of tensors with fixed~\emph{multilinear} rank $(r_1, \ldots, r_d)$, see \eg~\cite{uschmajew13,steinlechner16}.
    The elements of $\cM$ are called fixed-rank Tucker tensors.
    Assuming the underlying target tensor $A$ belongs to $\cM$, the low-rank tensor completion problem on $\cM$ can be formulated as minimizing
    \begin{equation}
        f: \cM \to \R\,, \quad
        f(X) = \frac{1}{2}\norm{\Proj_\Omega(X) - \Proj_\Omega(A)}_\F^2 \, .
    \end{equation}
    Here $\norm{ {}\cdot{} }_\F^2$ denotes the Frobenius norm for tensors.
    
    Let $\Theta = \R^{r_1 \times \cdots \times r_d}_\ast \times \R^{n_1 \times r_1}_\ast\times \cdots \times \R^{n_d \times r_d}_\ast$, where the subscript $\ast$ signifies the manifolds (open sets) of matrices (resp.~tensors) of full column rank (resp.~full multilinear rank) of the given size.
    Fixed-rank Tucker tensors of rank $(r_1,\dots,r_d)$ are parametrized by
    \begin{equation}\label{eq: parametrization Tucker}
            \tau: \Theta \to \cM\, , \quad
            (C, U_1, \ldots, U_d) \mapsto C \times_1 U_1 \times_2 U_2 \times \cdots \times_d U_d = C \bigtimes_{i = 1}^d U_i\, .
    \end{equation}
    Here, for tensors $A$ and matrices $B$ of compatible sizes, $A \times_i B$ denotes the contraction of $A$ and $B$ along the $i$-th mode of $A$ and the columns of $B$.
    By multilinearity, for $\theta = (C_1, U_1, \ldots, U_d) \in \Theta$ and $\zeta = (C_2, V_1, \ldots, V_d) \in T_\theta \Theta = \R^{r_1 \times \cdots \times r_d} \times \R^{n_1 \times r_1}\times \cdots \times \R^{n_d \times r_d}$ the differential of $\tau$ at $\theta$ is given by
    \begin{equation}
        D\tau(\theta)[\zeta] = C_2 \bigtimes_{i = 1}^d U_i + \sum_{j = 1}^d C_1 \bigtimes_{i \neq j} U_i \times_j V_j \, .
    \end{equation}
    The parametrization of $\cM$ by $\tau$ is highly non-unique, with its level sets being orbits of a group action on the parameters yielding the same tensors. 
    Nevertheless, it can be shown, e.g.~via a quotient formalism as in~\cite{uschmajew13}, that $\tau$ is indeed a submersion, that is, $D \tau(\theta) : T_\theta \Theta \to T_{\tau(\theta)} \cM$ is always surjective.
    
    With this parametrization, when optimizing on $\Theta$ we therefore aim to minimize
    \begin{equation}
        g(\theta) = (f \circ \tau)(\theta) = \frac{1}{2}\norm{\Proj_\Omega(\tau(\theta)) - \Proj_\Omega(A)}_\F^2\, .
    \end{equation}
    In the practical implementation of the optimization methods, it is important that neither $\tau$ nor $D\tau$ is ever explicitly evaluated, as the elements of $\cM \subset \R^{n_1 \times \cdots \times n_d}$ can easily be too large to be stored.
    However, for naCG and QnaCG this is not necessary.
    Here, we only require $\Proj_\Omega(\tau(\theta))$ and $D\tau(\theta_t)^\ast D\tau(\theta_t)$ for the linear systems.
    Both functions can be evaluated efficiently without forming the full tensors.
    In fact, geomCG (which operates directly on $\cM$) internally works with a parameter representation similar to $\tau$. However, for this algorithm, careful consideration of tangent space projections and retractions is necessary.
    We refer to~\cite{kressner14} for the details.    
    
    As an initial guess for the line searches we use the optimum step size of an unconstrained model of the target function around the current point.
    For geomCG the formula for this initial guess is given by \cite[Eq. (14)]{kressner14}
    \begin{equation}
        \gamma_t = \argmin_{\gamma} f(X_t + \gamma p_t) = -\frac{\inner{\Proj_\Omega(p_t)}{\Proj_\Omega(X_t - A)}_{\mathrm F}}{\inner{\Proj_\Omega(p_t)}{\Proj_\Omega(p_t)}_{\mathrm F}}\, , 
    \end{equation}
    for the methods on $\Theta$ we similarly obtain
    \begin{equation}
        \gamma_t = \argmin_{\gamma} g(\theta_t + \gamma \zeta_t) = -\frac{\inner{\Proj_\Omega(D\tau(\theta_t)[\zeta_t])}{\Proj_\Omega(\tau(\theta_t) - A)}_{\mathrm F}}{\inner{\Proj_\Omega(D\tau(\theta_t)[\zeta_t])}{\Proj_\Omega(D\tau(\theta_t)[\zeta_t])}_{\mathrm F}} \, .
    \end{equation}
    For naHB we use the parameters from Remark~\ref{ex:natural-heavy-ball} to determine the descent direction and additionally apply Armijo line search for step size control.

    On $\cM$, we use the truncated higher-order SVD as the retraction~\cite{kressner14}.
    The manifold $\Theta$ is a linear space up to a set of Lebesgue measure zero.
    Thus we use the map $\rR_\theta(\zeta) = \theta + \zeta$ as a retraction.
    Additionally, we orthogonalize the parameter representation $\theta_t$ \wrt the factor matrices $U_1,\dots,U_d$ after each iteration, which improves numerical stability.
    For the transport maps, we use the (natural) projection transport for both manifolds.
    Following the implementation of geomCG by the authors of \cite{kressner14}, we use Powell's criterion for restarting, that is, \cref{eq:restart-powell,eq:natural-restart-powell}.
    Similar to the previous section, we regularize the natural gradient and natural transport systems using Tikhonov regularization with the constant $\mu = 10^{-10}$ and solve the systems using the (linear) CG method.
    
    \paragraph*{Synthetic Data.}
    \begin{figure}[t]
    \includegraphics[width=0.49\linewidth]{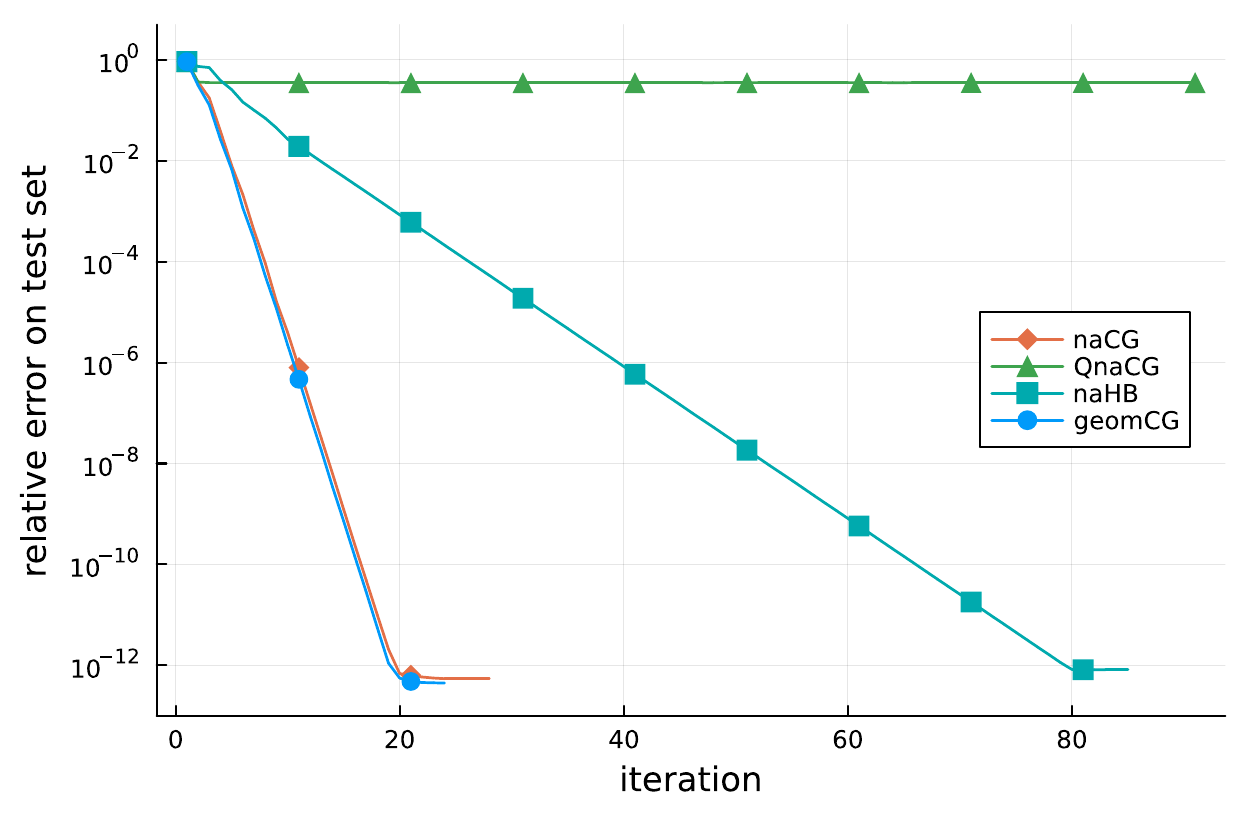}
    \includegraphics[width=0.49\linewidth]{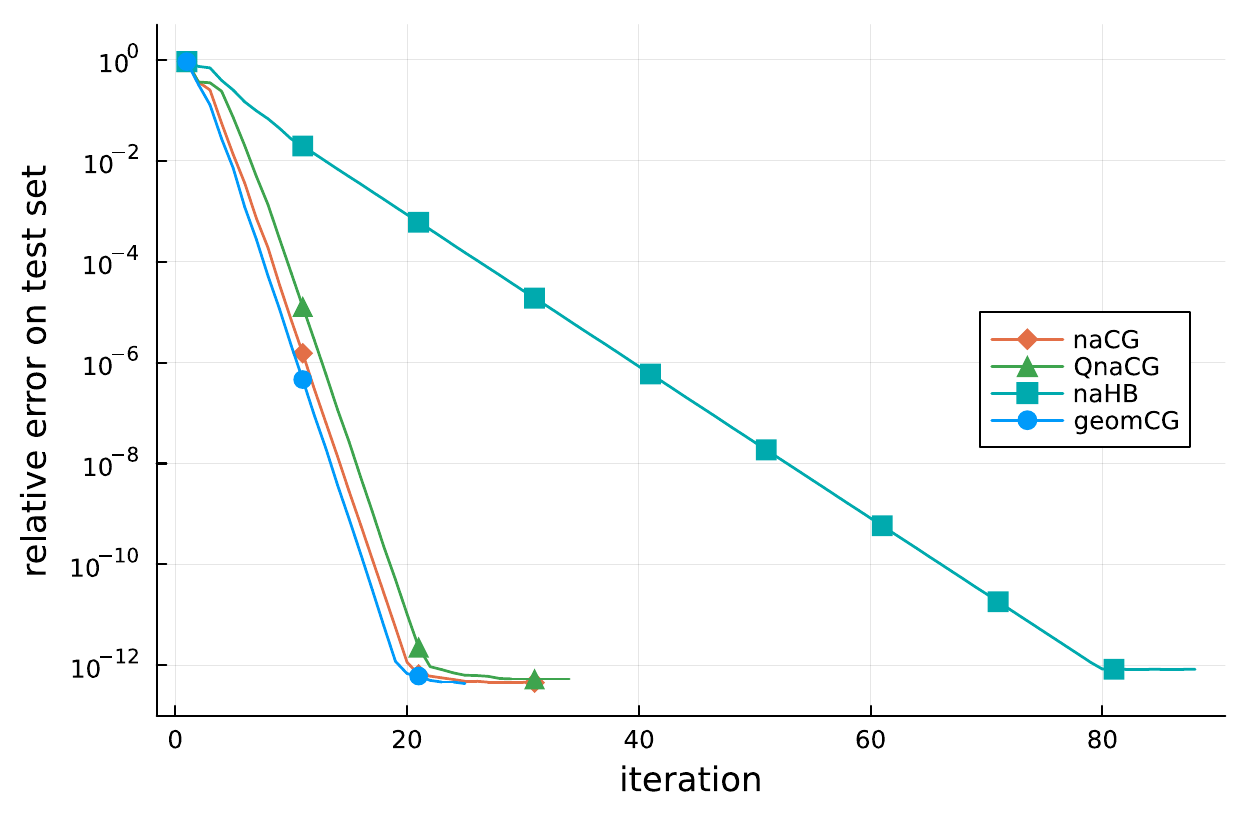}
    
    \includegraphics[width=0.49\linewidth]{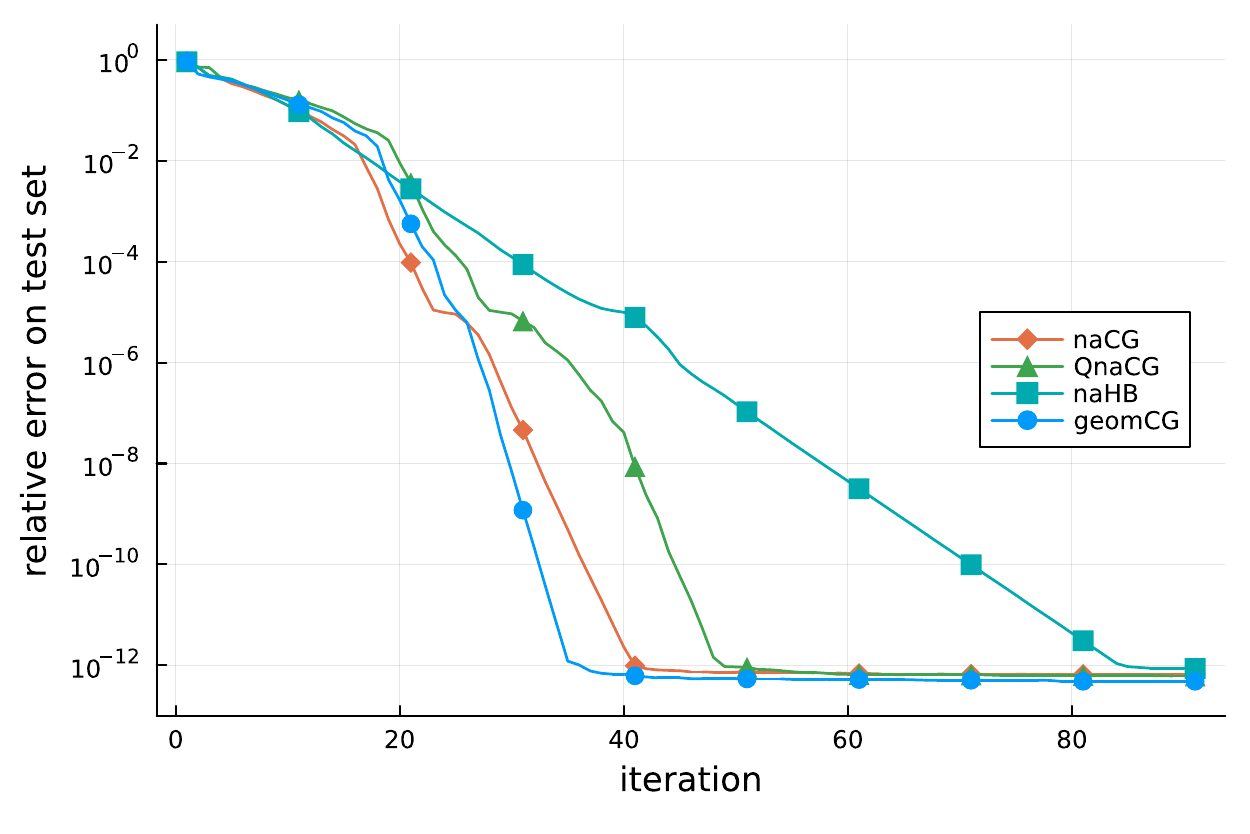}
    \includegraphics[width=0.49\linewidth]{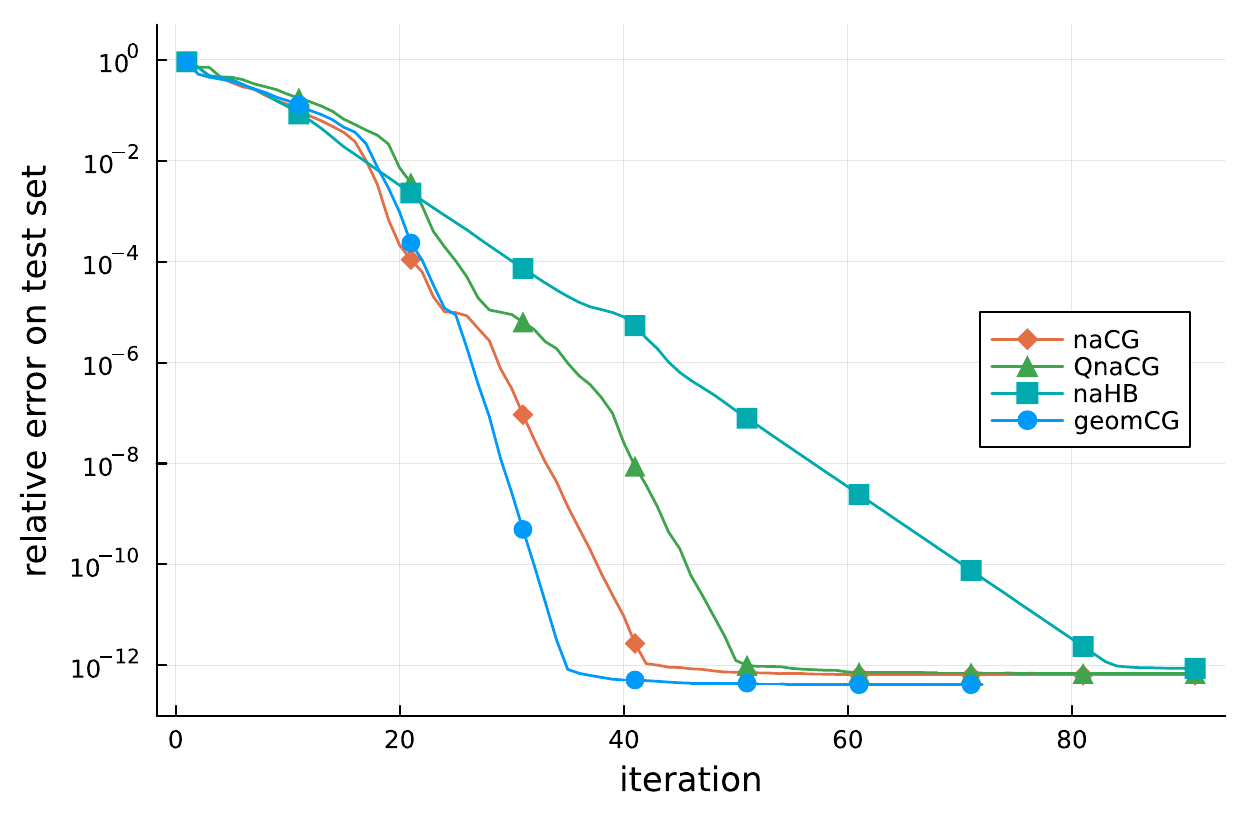}

    \caption{
    Results for tensor completion for tensors with dimensions $(100, 100, 100)$, ranks $(5, 5, 5)$, sampling rate $0.1$ for the FR coefficient (left column) and the PRP+ coefficient (right column).
    Initial points and target are random Gaussian tensors (top row) and tensors with exponentially decaying singular values (bottom row).
    The plots show the median relative error on the test set of $100$ runs.
    }
    \label{fig:tensor-completion-random}
\end{figure}

    We follow \cite[Section 4.2]{kressner14} and test the algorithms on synthetic tensors of order $d = 3$ with $n_i = n =  100$ and $r_i = r = 5$ for $i = 1, 2, 3$.
    The number of observed entries is chosen as $\abs{\Omega} = \lfloor 0.1 n^3 \rfloor$.
    We sample the set of observed entries $\Omega$ and a test set~$\Gamma$ of the same size randomly.
    We generate random target tensors with ranks  $(r, r, r)$ in two ways:
    The first is sampling the entries of $C \in \R^{r\times r\times r}$ and $U_i \in \R^{n \times r}$, $i = 1, 2, 3$ from a standard normal distribution and computing the target as $A = C \times_1 U_1 \times_2 U_2 \times_3 U_3$.
    The second way is prescribing exponentially decaying singular values in one mode of the core tensor $C$.
    That is, we set $A = C \times_1 \diag(q^{1-k})_{k = 1, \ldots,r} U_1 \times_2 U_2 \times_3 U_3$ for $q = \sqrt[r-1]{\kappa}$.
    Here, $U_1, U_2, U_3$ and $\mathrm{reshape}(C, (r, r^2))^\T$ are the Q-factors of a QR decomposition of matrices sampled from a standard normal distribution.
    In the experiments, we use $\kappa = 10^{-5}$.
    For more details on the generation of the target tensors we refer the reader to the provided code.    

    Finding a good initial point is a difficult problem in itself.
    We choose a rank-$(r, r, r)$ Tucker approximation of the observed entries of the target tensor $\Proj_\Omega(A)$ which can be obtained through a higher-order SVD \cite{delathauw00}.

    In the experiments we compare the methods for the coefficients $\beta_t^\text{FR}$ and $\beta_t^\text{PRP+}$.
    Note that originally, geomCG was proposed using $\beta_t^\text{PRP+}$.
    All methods were stopped after 90 iterations or when the relative error on the observed set was small enough, that is, when
    \begin{equation}
        \frac{\norm{\Proj_\Omega(\tau(\theta)) - \Proj_\Omega(A)}_\F}{\norm{\Proj_\Omega(A)}_\F} \leq 10^{-12} \, .
    \end{equation}
    Numerical results are provided in \cref{fig:tensor-completion-random}.
    The plots show the median relative error on the test set~$\Gamma$.
    We observe that naCG only matches geomCG, \ie RCG on $\cM$, in some cases.
    While in theory one step of naCG on $\Theta$ matches one step of RCG on $\cM$ in first order and we thus expect the same asymptotic convergence rates, in practice, factors like different step sizes and numerical inaccuracies can result in different actual rates.
    For example, in the plots for tensors with prescribed singular values naCG clearly has a different convergence rate in practice.
    This is likely due to the bad conditioning of the linear systems for the natural gradient and transport.
    We note that naCG always performs better than QnaCG, which seems to be rather sensitive to the choice of hyperparameters: for example, QnaCG with $\beta_t^\text{FR}$ fails to converge for random Gaussian tensors.
    The naHB method always converges, but for Gaussian tensors only after increasing the Tikhonov constant to $10^{-8}$.
    Its convergence is always slower than the CG-based~methods.
        
    \paragraph*{Hyperspectral Image.}

    We also test the algorithms on real-world data and consider the completion of the hyperspectral image "Ribeira" \cite{foster04} from only a fraction of its entries.
    The hyperspectral image is given as an order-3 tensor with dimensions $1017 \times 1340 \times 33$, \ie, there are $33$ "color" channels.
    We follow \cite{signoretto11,kressner14} and resize the tensor to dimension $203 \times 268 \times 33$ through bilinear interpolation.
    
    In order to determine a good initial point, we follow the initialization procedure described in \cite[Section 4.3]{kressner14}.
    Briefly summarized, one starts with a random tensor with multilinear ranks $(1, 1, 1)$ and runs the algorithm until some stopping criterion is satisfied.
    The multilinear rank of the solution is then artificially increased and the result is used as the new starting guess.
    This procedure is repeated until a prescribed multilinear rank is reached.

    \begin{table}[t]
\centering
\small
\begin{tabularx}{\linewidth}{X cc cc cc}
    \toprule
    Sampling Percentage
    & \multicolumn{2}{c}{$10\%$} & \multicolumn{2}{c}{$30\%$} & \multicolumn{2}{c}{$50\%$} \\
    & NRMSE & time [$10^2$s] & NRMSE & time [$10^2$s] & NRMSE & time [$10^2$s] \\
    \midrule
    {geomCG-FR} & \textbf{0.040} & 0.07 & 0.042 & 0.16 & \textbf{0.042} & 0.31 \\
    naCG-FR & \textbf{0.040} & 0.11 & 0.042 & 0.26 &\textbf{0.042} & 0.38 \\
    QnaCG-FR & 0.096 & 0.04 & 0.081 & 0.13 & 0.088 & 0.20 \\
    \midrule
    {geomCG-PRP+*} & 0.047 & 0.6 & 0.046 & 1.1 & 0.046 & 1.9 \\
    {geomCG-PRP+} & 0.043 & 0.08 & \textbf{0.039} & 0.17 & \textbf{0.042} & 0.26 \\
    naCG-PRP+ & 0.043 & 0.16 & \textbf{0.039} & 0.29 & \textbf{0.042} & 0.46 \\
    QnaCG-PRP+ & 0.043 & 0.13 & 0.040 & 0.22 & \textbf{0.042} & 0.41 \\
    \bottomrule
\end{tabularx}
\caption{NRMSEs for tensor completion on the hyperspectral image "Ribeira" for maximum multi-linear rank $(15, 15, 6)$ for different sampling rates and coefficients (FR and PRP+) for naCG, QnaCG and geomCG.
Results marked with * were reported in \cite{kressner14} and are provided for reference.}
\label{tab:tensor-completion-hyperspectral}
\end{table}

    Results for different sampling percentages are shown in \cref{tab:tensor-completion-hyperspectral} for maximum ranks $(15, 15, 6)$.
    We report the quality of the solution in terms of the normalized root mean squared error, which is given as
    \begin{equation}
        \mathrm{NRMSE}(X, A) = \frac{\norm{P_{\Omega^c}(X) - P_{\Omega^c}(A)}_\F}{(\max(P_{\Omega^c}(A)) - \min(P_{\Omega^c}(A) ))\sqrt{\abs{\Omega^c}}} \, .
    \end{equation}
    We observe that naCG always matches the NRMSE achieved by geomCG.
    In this experiment, we also compare absolute convergence times (in seconds), including the initialization procedure described above.
    Since for QnaCG only one linear system has to be solved, as compared to two linear systems for naCG, QnaCG is faster than naCG in all cases.
    However, this sometimes comes at the cost of worse qualitative performance.
    In some cases, QnaCG can achieve an error similar to that of naCG. However, like in the previous experiment, QnaCG is unstable for $\beta_t^\text{FR}$ and cannot provide good results. 
    Note that geomCG is also faster than naCG in this experiment.
    This reflects the fact that in this particular framework of tensor completion there is no real need for our naCG method using the naive parametrization~\eqref{eq: parametrization Tucker} of fixed-rank Tucker tensors. 
    As noted in the beginning of this experiment this manifold represents an example where the tools of (embedded) Riemannian optimization and the RCG method can be efficiently employed.
    This, however, is not always the case and this experiment confirmed that naCG can successfully emulate RCG.
    
    \subsection{Physics Informed Learning}
    \label{sec:experiment-pinn}

    We examine the proposed methods in an experiment for a physics-informed neural network (PINN), following the experiments in \cite[Section 5.4]{nouy26}.
    This is a more relevant scenario for the proposed method compared to the previous two experiments given that neural networks are indeed usually trained directly through their parameters.
    
    In physics-informed learning, the task is to learn the solution to a partial differential equation from data.
    Consider a PDE given in strong form
    \begin{equation}
        A(u) = f
    \end{equation}
    with forcing term $f \in L^2(\Omega)$, $u$ in a suitable subspace of $L^2(\Omega)$ and boundary conditions.
    For a given hypothesis class $\cH \subset L^2(\Omega)$ of functions satisfying the boundary and regularity conditions, the learning task is usually to minimize the $L^2$-norm of the residual:
    \begin{equation}
        \min_{u \in \cH} \norm{A(u) - f}_{L^2(\Omega)}^2 \, . \label{eq:true-risk}
    \end{equation}
    This task is an instance of risk minimization.
    In practice, the true risk cannot be computed exactly.
    Instead, one minimizes an empirical risk
    \begin{equation}
        \frac{1}{m} \sum_{i = 1}^m (A(u)(x_i) - f(x_i))^2 \, \label{eq:empirical-risk}
    \end{equation}
    for given data points $x_1, \ldots, x_m \in \Omega$.
    Following~\cite{nouy26}, we choose as model class not the solutions~$\cH$ but instead the residuals
    \begin{equation}
        \cM \coloneqq \{A(u) - f: u \in \cH\},
    \end{equation}
    equipped with the standard $L_2(\Omega)$ metric.
    We model $\cH$ with a small multi-layer perceptron (MLP) consisting of two hidden layers (5 neurons each plus an additional bias neuron) and a hyperbolic tangent activation function.
    The output layer is affine linear. However, we modify the output to enforce the boundary conditions, see below.
    Note that in this setting, it is not clear whether~$\cM$ is actually a manifold when allowing arbitrary MLP parameters, but we ignore this formal difficulty as it does not pose a practical problem.
    The parameter manifold $\Theta$ is the vector space of MLP parameters, which we equip with the canonical retraction and the natural projection transport.
    
    For training, we initialize the MLP parameters by sampling i.i.d.~from a standard normal distribution.
    Following \cite{nouy26} we choose the step sizes for all methods using gradient clipping, that is, we use 
    \begin{equation}
        \gamma_t = \min(\frac{1}{\norm{\ngrad g(\theta_t)}}, 0.1) \, .
    \end{equation}
    For naHB, this means the parameters are chosen exactly as in Remark~\ref{ex:natural-heavy-ball}.
    For naCG and QnaCG we use the (natural) restart-on-non-sufficient-descent rule with $\alpha = 0.1$ for restarting and stop the algorithms after 150 iterations.
    
    Since we cannot compute the true risk~\eqref{eq:true-risk} and the $L_2(\Omega)$ inner product on $\cM$, we cannot solve the natural gradient and natural transport systems exactly.
    Instead, we solve empirical versions with Tikhonov regularization.
    For the natural gradient, the Tikhonov regularized empirical system is given by
    \begin{equation}
        \left(\sum_{i = 1}^m D\tau_{x_i}(\theta_t)^* D\tau_{x_i}(\theta_t) + \mu I\right) \ngrad g(\theta_t) = \sum_{i = 1}^m \rgrad g_{x_i}(\theta_t) \, ,
    \end{equation}
    where $\tau_{x_i}(\theta) = \tau(\theta_t)(x_i)$ and, here, $g_{x_i}(\theta_t) = \norm{\tau_{x_i}(\theta_t)}^2$ for $i = 1, \ldots, m$.
    Note that usually, in least-squares problems one has $g_{x_i}(\theta_t) = \norm{\tau_{x_i}(\theta_t) - y^i}^2$.
    However, since $\tau: \Theta \to \cM$ here maps to the space of residual functions, we have $y^i = 0$ for all $i$. 
    The explicit parameterizations $\tau$ for two different PDEs will be discussed below.
    For the natural projection transport, the empirical regularized system is given similarly by
    \begin{equation}
        \left(\sum_{i = 1}^m D\tau_{x_i}(\theta_t)^* D\tau_{x_i}(\theta_t) + \mu I \right) \chi_t = \left(\sum_{i = 1}^m D\tau_{x_i}(\theta_t)^* D\tau_{x_i}(\theta_{t-1})\right) \zeta_{t-1}\, ,
    \end{equation}
    In the experiments, we used $\mu = 10^{-4}$ for both linear systems.
    For more details on the empirical approximations for risk minimization we refer to \cite[Sections 2.3, 3.4]{klug26}.
    
    An experimental comparison of RCG coefficients showed that the (natural) Fletcher--Reeves coefficient performed significantly better than the Polak--Ribière--Polyak coefficient; therefore, we only include plots for $\beta^\text{FR}$ and $\beta^\text{FR-N}$ in the following.
    
    \paragraph{Linear Advection-Diffusion.}

\begin{figure}
    \includegraphics[width=0.49\linewidth]{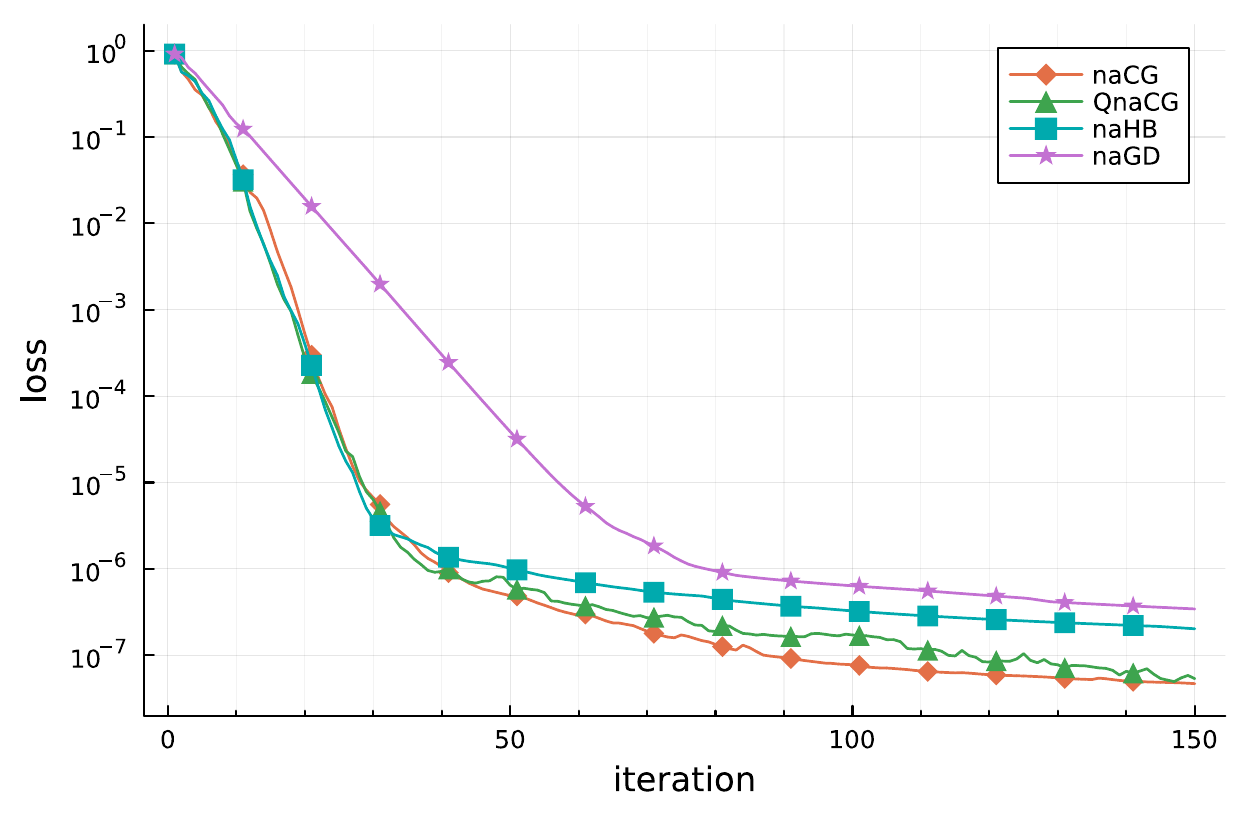}
    \includegraphics[width=0.49\linewidth]{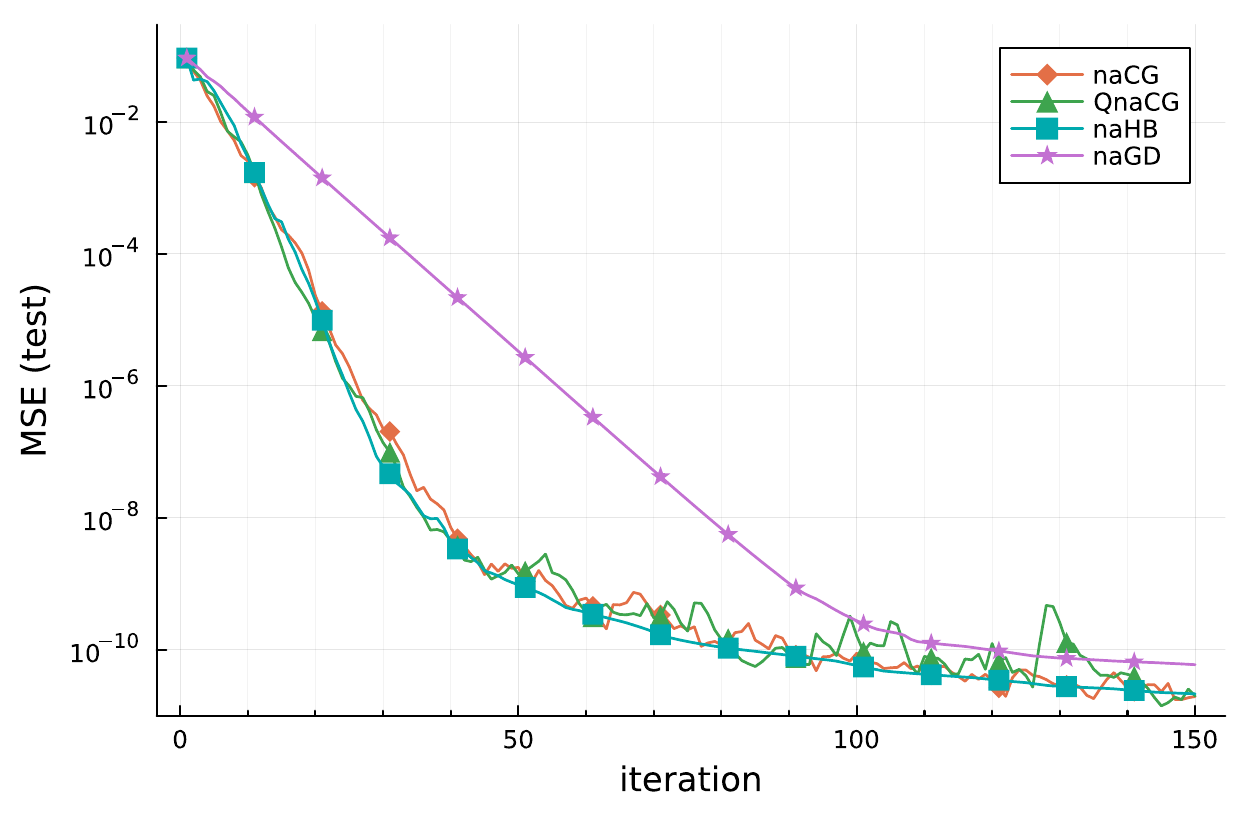}
    \caption{
        Training of PINN for linear advection-diffusion equation with naCG, QnaCG, natural Heavy Ball (naHB) and natural gradient descent (naGD).
        Both naCG and QnaCG use the Fletcher-Reeves coefficient.
        The plots show the median training loss (left) and the median test mean squared error between the true and predicted solution (right) for $30$ runs with different random initializations.
    }
    \label{fig:linear-pde}
\end{figure}

    Following \cite[Section 5.4.1]{nouy26}, we consider the one-dimensional linear advection-diffusion equation
    \begin{equation}
        -\nu \frac{\partial^2 u}{\partial x^2} (x) + \frac{\partial u}{\partial x}(x) = 1
    \end{equation}
    on $\Omega = [0, 1]$ with homogeneous Dirichlet boundary conditions $u(0) = u(1) = 0$.
    The solution is given by
    \begin{equation}
        u^\ast(x) = \frac{1 - \exp(\frac{x}{\nu})}{\exp(\frac{1}{\nu}) -1} + x\, .
    \end{equation}
    Let $\Theta$ denote the (linear) space of MLP parameters and denote by $\rN_\theta: \R \to \R$ the MLP described above with parameters $\theta \in \Theta$.
    To enforce the boundary conditions, we choose
    \begin{equation}
        \cH = \{\rN_\theta(x) \cdot x (1-x): \theta \in \Theta\} \, .
    \end{equation}
    The model manifold is hence given by
    \begin{equation}
        \cM = \{- \nu \frac{\partial^2 h}{\partial x^2}(x) + \frac{\partial h}{\partial x}(x) - 1 : h \in \cH\} 
    \end{equation}
    with the parametrization $\tau: \Theta \to \cM$ given by
    \begin{equation}
         \tau(\theta) = -\nu \frac{\partial^2 h(\theta)}{\partial x^2} + \frac{\partial h(\theta)}{\partial x} - 1 \, , \qquad h(\theta)(x) = \rN_\theta(x) \cdot x (1-x) \, .
    \end{equation}
    For the experiment we choose $\nu = 0.2 $, $m = 1000$ equally spaced data points $x_i \in [0, 1]$ for training and $10000$ equally spaced test points.
    \cref{fig:linear-pde} shows the training loss, that is, the empirical error, and the mean squared error between the predicted and true solution $u^*$ on the test points.
    There is no clear difference in convergence behavior between naCG, QnaCG and~naHB.

    \paragraph{Non-Linear Reaction-Diffusion.}

\begin{figure}
    \includegraphics[width=0.49\linewidth]{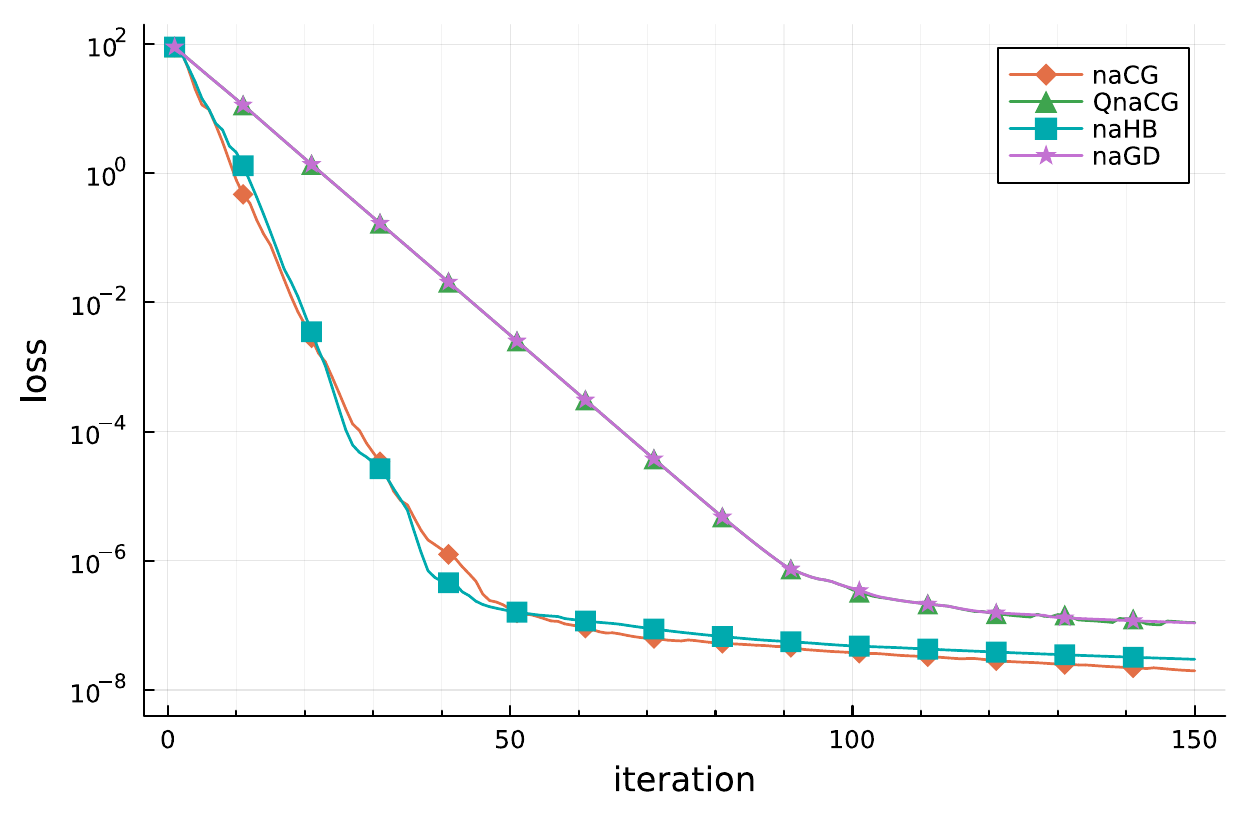}
    \includegraphics[width=0.49\linewidth]{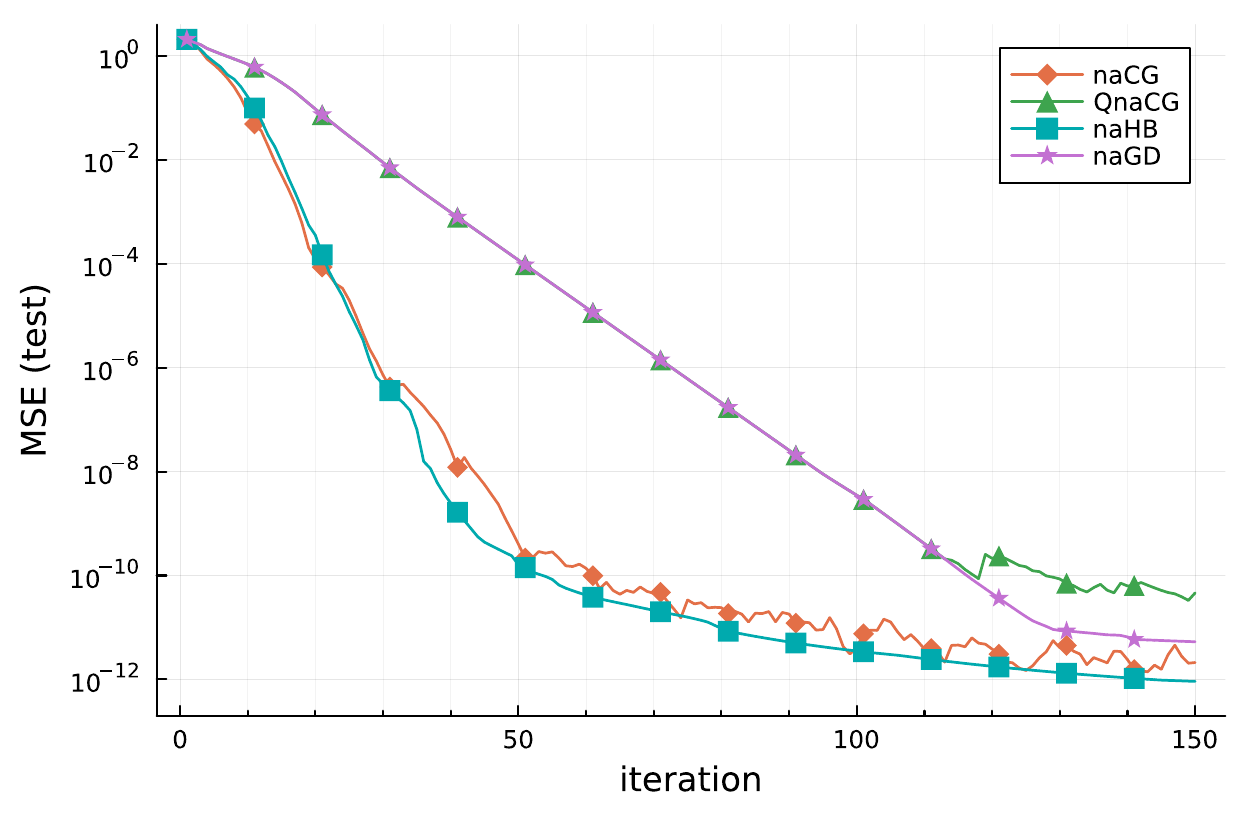}
    \caption{
        Training of PINN for non-linear reaction-diffusion equation with naCG, QnaCG, natural Heavy Ball (naHB) and natural gradient descent (naGD).
        Both naCG and QnaCG use the FR coefficient.
        The plots show the median training loss (left) and the median test mean squared error between the true and predicted solution (right) for $30$ runs with different random initializations.
    }
    \label{fig:non-linear-pde}
\end{figure}

    Following \cite[Section 5.4.2]{nouy26} we also test the algorithms on the one-dimensional non-linear reaction-diffusion equation
    \begin{equation}
        -\frac{\partial^2 u}{\partial x^2} (x) + u(x)^3 = \pi^2 \cos(\pi x) + \cos(\pi x)^3
    \end{equation}
    on $\Omega = [-1, 1]$ with homogeneous Neumann boundary conditions $\frac{\partial u}{\partial x}(-1) = \frac{\partial u}{\partial x}(1) = 0$.
    The solution to this PDE is given by $u^\ast(x) = \cos(\pi x)$.
    To enforce the boundary conditions, the output of the MLP is modified such that the elements $h \in \cH$ are given by 
    \begin{equation}
        h(\theta')(x) = \rN_\theta(x) \cdot (1 - x^2)^2 + p_1 + p_2 (\frac{x^3}{3}-x) \, ,
    \end{equation}
    where $p_1, p_2 \in \R$ are additional learnable parameters and $\theta' = (\theta, p_1, p_2)$.
    This means that in this setting the parameter manifold $\Theta$ comprises the MLP parameters $\theta$ and $p_1, p_2 \in \R$.
    The parametrization is hence given by
    \begin{equation}
        \tau(\theta') = -\frac{\partial^2 h(\theta')}{\partial x^2}(x) + h(\theta')(x)^3 - \pi^2 \cos(\pi x) - \cos(\pi x)^3 \, .
    \end{equation}
    We use $m = 1000$ equally spaced data points $x_i \in [-1, 1]$ for training and $10000$ points for testing.
    \cref{fig:non-linear-pde} shows the training loss and the mean squared error between the predicted and true solution $u^*$ on the test points.
    Here, QnaCG does not improve over classic natural gradient descent.
    We found that QnaCG could be improved by using the restart-on-non-descent restart strategy instead of restart-on-non-sufficient descent.
    It then performed similarly to naCG and naHB.
    This fact seems to confirm our impression that QnaCG is very sensitive to the choice of hyperparameters.
    Concerning naCG and naHB, there is again no obvious difference in convergence behavior.
    This shows that naCG indeed serves as a parameter-free alternative to naHB by automating the choice of $\beta$.

    \section{Conclusion}
    
    In this work, we derived a natural Riemannian conjugate gradient method (naCG) which combines the ideas of the natural gradient by \citet{amari98} and the Riemannian non-linear CG (RCG) method by emulating the RCG update rule for the model manifold on the parameter manifold.
    We showed how to adapt several popular RCG coefficients to the naCG setting and, for the case where the transport map on the model manifold is the projection transport, we provided an explicit formula for transporting the previous descent direction according to the geometry of the model manifold.
    By interpreting naCG as a Riemannian conjugate gradient on the parameter manifold method with respect to a suitable semi-metric, we deduced convergence results for naCG analogous to those for RCG.
    Whether similar results also exist for the quasi-natural Riemannian conjugate gradient (QnaCG) method, however, remains an open question. 
    
    The underlying paradigm of the natural gradient is that the geometry of the model manifold is better suited for optimization than that of the parameter manifold.
    In such a setting, one thus expects a better (local) convergence rate for naCG when compared to QnaCG and standard RCG.
    However, we are not aware of any result quantifying the convergence rates which is hence left for possible future investigation.

    In our numerical experiments we did not study the performance of the algorithms with respect to wall clock time.
    In the naCG and QnaCG methods, one needs to solve up to two linear systems per iteration.
    Depending on the application and implementation, this can add significant computational effort to the algorithms which could result in naCG converging slower \wrt wall clock time than the other methods, although it converges faster \wrt the number of iterations.
    While approximations have been proposed for some applications (\eg \cite{martens15, klug26}) designing efficient solvers for the linear systems is an important direction for further research.
 
	\FloatBarrier

    \appendix
    
    \section{Derivation of Natural RCG Coefficients}
    \label{app:derivation-coefficients}

    In the following we provide brief derivations for the remaining RCG coefficients for the case where the transport map is the projection transport given in \cref{eq:orthogonal-transport}.

    \paragraph*{Hestenes--Stiefel Coefficient.} 
    The Riemannian adaptation of the \emph{Hestenes--Stiefel} (HS) coefficient \cite{hestenes52} on the model manifold $\cM$ is given by
    \begin{equation}
        \beta_t^\text{HS} =
        \frac{\inner{\rgrad f(x_t)}{\rgrad f(x_t) - \T_{x_{t-1} \to x_t}(\rgrad f(x_{t-1}))}_{x_t}}
        {\inner{\rgrad f(x_t)}{\T_{x_{t-1} \to x_t}(p_{t-1})}_{x_t} - \inner{\rgrad f(x_{t-1})}{p_{t-1}}_{x_{t-1}}} \, ,
    \end{equation}
    where $p_{t-1}$ is the previous descent direction.
    The numerator is equal to the numerator of the PRP coefficient.
    Recall that $p_{t-1} = D\tau(\theta_{t-1}) \zeta_{t-1}$.
    For the projection transport we have seen in \cref{sec:projection-transport} that a vector $\chi_t \in T_{\theta_t} \Theta$ satisfies $D\tau(\theta_t) \chi_t = \T_{x_{t-1} \to x_t}(p_{t-1})$ iff
    \begin{equation}
        D\tau(\theta_{t})^\ast D\tau(\theta_{t}) \chi_t = D\tau(\theta_t)^\ast D\tau(\theta_{t-1}) \zeta_{t-1}\, 
    \end{equation}
    holds.
    Thus we obtain
    \begin{align}
        \inner{\rgrad f(x_t)}{\T_{x_{t-1} \to x_t}(p_{t-1})}_{x_t}
        &= \inner{D\tau(\theta_t)\ngrad g(\theta_t)}{D\tau(\theta_t) \chi_t}_{x_t} \\
        &= \inner{\ngrad g(\theta_t)}{D\tau(\theta_t)^*D\tau(\theta_{t-1}) \zeta_{t-1}}_{\theta_t} \, .
    \end{align}
    In a similar way we get
    \begin{align}
        \inner{\rgrad f(x_{t-1})}{p_{t-1}}_{x_{t-1}}
        &= \inner{D\tau(\theta_{t-1})^\ast D\tau(\theta_{t-1})\ngrad g(\theta_{t-1})}{\zeta_{t-1}}_{\theta_{t-1}} \\
        &= \inner{\rgrad g(\theta_{t-1})}{\zeta_{t-1}}_{\theta_{t-1}} \, .
    \end{align}
    Therefore, a natural version of the Riemannian Hestenes--Stiefel coefficient is given by
    \begin{equation}
        \beta_t^\text{HS-N}
        \coloneqq \frac{\inner{\ngrad g(\theta_t)}{\rgrad g(\theta_t) - D\tau(\theta_t)^\ast D\tau(\theta_{t-1}) \ngrad g(\theta_{t-1})}_{\theta_t}}
        {\inner{\ngrad g(\theta_t)}{D\tau(\theta_t)^*D\tau(\theta_{t-1}) \zeta_{t-1}}_{\theta_t} - \inner{\rgrad g(\theta_{t-1})}{\zeta_{t-1}}_{\theta_{t-1}}} \, .
    \end{equation}

    \paragraph{Other Coefficients.} 
    The Riemannian versions of the \emph{Dai--Yuan} (DY) coefficient \cite{dai99}, \emph{Liu--Storey} (LS) coefficient \cite{liu91} and \emph{Conjugate Descent} (CD) coefficient \cite{fletcher01} along with their natural versions are given in \cref{tab:coefficients}.
    After the previous considerations, the calculations for their natural versions are straightforward.

    \section{Verification of Assumption \ref{ass:transport-retraction-relation} in Example~\ref{ex:sphere-ellipse}}
    \label{app:transport-map-retraction-sphere}

    In the setting of Example~\ref{ex:sphere-ellipse}, we have $D\tau(\theta)^+ = B^\frac{1}{2} \Proj_\cM$.
    Let $\Proj_\Theta = \Proj_{T_{\theta_{t+1}} \Theta}$, $\Proj_\cM = \Proj_{T_{\tau(\theta_{t+1})} \cM}$ and $\alpha = \norm{\theta_t + \gamma_t \zeta_t}$.
    Writing $x_{t+1} = \tau(\theta_{t+1}) = B^{-\frac{1}{2}} \theta_{t+1}$ and $\Proj_{\Theta}^\perp = I - \Proj_\Theta$, it holds that
    \begin{equation}
        \T^\rN_{\theta_t \to \theta_{t+1}} 
        = B^\frac{1}{2} \Proj_\cM B^{-\frac{1}{2}} 
        = B^\frac{1}{2} (I - \frac{B x_{t+1} x_{t+1}^\T B}{x_{t+1}^\T B^2 x_{t+1}}) B^{-\frac{1}{2}}
        = I - \frac{B \theta_{t+1} \theta_{t+1}^\T}{\theta_{t+1}^\T B \theta_{t+1}} 
        = I - \frac{\theta_{t+1}^\T \theta_{t+1}}{\theta_{t+1}^\T B \theta_{t+1}} B \Proj_{\Theta}^\perp\, .
    \end{equation}
    We obtain
    \begin{align}
        \norm{B^\frac{1}{2} \Proj_\cM B^{-\frac{1}{2}} \zeta_t - \frac{1}{\alpha}\Proj_\Theta \zeta_t}_*
        &= \norm{D\tau(\theta_{t+1})^+ D\tau(\theta_{t}) \zeta_t - D R_\theta(\gamma_t \zeta_t)[\zeta_t]}_*\\
        &= \norm{(1 - \frac{1}{\alpha}) \Proj_\Theta \zeta_t + (I - \frac{\theta_{t+1}^\T \theta_{t+1}}{\theta_{t+1}^\T B \theta_{t+1}} B) \Proj_\Theta^\perp \zeta_t}_\ast\\
        &\leq \norm{(1 - \frac{1}{\alpha}) \Proj_\Theta \zeta_t}_\ast + \norm{(I - \frac{\theta_{t+1}^\T \theta_{t+1}}{\theta_{t+1}^\T B \theta_{t+1}} B) \Proj_\Theta^\perp \zeta_t}_\ast \, .
    \end{align}
    It has been shown in~\cite[Example 4.5]{sato22} that $\norm{(1 - \frac{1}{\alpha}) \Proj_\Theta \zeta_t} \leq C_0 \gamma_t \norm{\zeta_t}^2$ for the constant $C_0 = 4 \sqrt{2/(349+85\sqrt{17})} \approx 0.2139$.
    For the second term, substituting $\theta_{t+1} = \frac{\theta_t + \gamma_t \zeta_t}{\norm{\theta_t + \gamma_t \zeta_t}} $ and considering $\theta_t^\T \zeta_t = 0$, we obtain
    \begin{equation}
        \Proj_\Theta^\perp \zeta_t 
        = \frac{(\theta_t + \gamma_t \zeta_t)(\theta_t + \gamma_t \zeta_t)^\T}{(\theta_t + \gamma_t \zeta_t)^\T (\theta_t + \gamma_t \zeta_t)} \zeta_t
        = \frac{\gamma_t \norm{\zeta_t}^2}{\norm{\theta_t + \gamma_t \zeta_t}^2} (\theta_t + \gamma_t \zeta_t)
    \end{equation}
    Therefore it holds that
    \begin{align}
        \norm{(I - \frac{\theta_{t+1}^\T \theta_{t+1}}{\theta_{t+1}^\T B \theta_{t+1}} B) \Proj_\Theta^\perp \zeta_t}_\ast
        &= \gamma_t \norm{\zeta_t}^2 \norm{\frac{\theta_t + \gamma_t \zeta_t}{\norm{\theta_t + \gamma_t \zeta_t}^2} - \frac{B(\theta_t + \gamma_t \zeta_t)}{(\theta_t + \gamma_t \zeta_t)^\T B (\theta_t + \gamma_t \zeta_t)}}_\ast \\
        &\leq \frac{\rho_2 \kappa(B)}{\norm{\theta_t + \gamma_t \zeta_t}} \gamma_t \norm{\zeta_t}^2
        \leq \rho_2 \kappa(B) \gamma_t \norm{\zeta_t}^2\, ,
    \end{align}
    since for any positive definite matrix $C \in \R^{n \times n}$ and non-zero vector $x \in \R^n$ we have
    \begin{equation}
       \norm{\frac{Cx}{x^\T C x} - \frac{x}{x^\T x}}
       = \norm{\left(I - \frac{x x^\T}{x^\T x}\right) \frac{Cx}{x^\T C x}}
       \leq \norm{\frac{Cx}{x^\T C x}}
       \leq \frac{\kappa(C)}{\norm{x}} \, 
    \end{equation}
    and $\norm{\theta_t + \gamma_t \zeta_t} \geq 1$.
    Altogether, considering $\kappa(B) = \kappa(D\tau(\theta)^{-1})^2 = \frac{\rho_2^2}{\rho_1^2}$ and using Lemma~\ref{lem:norm-equivalence} we thus have
    \begin{equation}
         \norm{B^\frac{1}{2} \Proj_\cM B^{-\frac{1}{2}} \zeta_t - \frac{1}{\alpha}\Proj_\Theta \zeta_t}_*
         \leq \rho_2 (C_0 +  \kappa(B)) \gamma_t \norm{\zeta_t}^2
         \leq \left(\frac{C_0 \rho_2}{\rho_1^2} + \frac{1}{\rho_2}\right) \gamma_t \norm{\zeta_t}_\ast^2 \, ,
    \end{equation}
    which shows that assumption~\ref{ass:transport-retraction-relation} holds.

    \paragraph*{Disclosure on AI Use.}
    Generative AI tools were used to assist with literature searches and verification of grammatical and mathematical correctness after the completion of a full version of the manuscript.
    Research questions, proofs and examples were derived without prompting AI tools. The code used for the numerical experiments was created without the use of AI tools.
    All AI-assisted content was reviewed and verified by the authors.
    The authors assume responsibility for all content.

    \paragraph*{Acknowledgments.}
    The work of H.S. was supported by JSPS KAKENHI Grant Numbers JP25K07125, JP25K03082, and JP24K14985. The work of A.U. was supported by the Deutsche Forschungsgemeinschaft (DFG, German Research Foundation) – Projektnummer 506561557.

    {\small
	\bibliography{bibliography}
	\bibliographystyle{plainnat}
}
    
\end{document}